\documentclass[10pt]{amsart}
\usepackage[utf8]{inputenc}
\usepackage{tikz,float}
\usetikzlibrary{patterns}
\usetikzlibrary{decorations.pathreplacing}

\usepackage{amssymb,amsthm,amsmath}
\usepackage{mathrsfs}
\usepackage{enumerate}
\usepackage{graphicx,xcolor}
\usepackage{setspace}
\usepackage[hidelinks]{hyperref}
\usepackage{comment}

\usepackage{pgfplots}
\usepgfplotslibrary{fillbetween}
\usetikzlibrary{calc}
\pgfplotsset{compat=1.18}

\usepackage[paper=a4paper, left=1.2in, right=1.2in, top=1.2in, bottom=1.2in]{geometry}
\newcommand{\R}{\mathbb{R}}

\newcommand{\Z}{\mathbb{Z}}

\newcommand{\e}{\varepsilon}

\newcommand{\ba}{\mathbf{a}}

\newcommand{\cA}{\mathcal{A}}
\newcommand{\cD}{\mathcal{D}}

\numberwithin{equation}{section}

\newtheorem{theorem}{Theorem}[section]
\newtheorem{lemma}[theorem]{Lemma}
\newtheorem{corollary}[theorem]{Corollary}
\newtheorem{proposition}[theorem]{Proposition}
\newtheorem{definition}[theorem]{Definition}

\theoremstyle{remark}
\newtheorem{remark}[theorem]{Remark}
\newtheorem*{claim}{Claim}

\theoremstyle{definition}

\definecolor{PaperBlue}{HTML}{1F4E79}
\definecolor{PaperYellow}{HTML}{9C7400}

\hypersetup{
    pdftitle={Generalized Entropic Rogers--Shephard Inequalities},
    pdfauthor={Silouanos Brazitikos and Christos Pandis},
    pdfkeywords={Rogers--Shephard inequality, Shannon entropy, Renyi entropy,
      log-concavity, Ball's bodies, majorization},
    colorlinks=true,
    linkcolor=PaperBlue,
    citecolor=PaperYellow,
    urlcolor=PaperBlue!80!black
}

\title{Generalized Entropic Rogers--Shephard Inequalities}

\author{Christos Pandis}
\address{Department of Mathematics \& Applied Mathematics,
University of Crete, Voutes Campus, 70013 Heraklion, Greece}
\email{chrpandis@gmail.com}


\begin{document}

\begin{abstract}
We establish sharp R\'enyi entropy bounds for linear images of
independent copies of a log-concave random vector when the coefficient
matrix has a one-dimensional kernel generated by a nonnegative vector.
This gives an entropic counterpart of the weighted higher-order
Rogers--Shephard inequality for every order \(p\in[1,\infty]\),
including the higher-order, unbalanced, and classical cases.
Using the log-Brunn--Minkowski inequality, we also obtain an entropic lifting of the $B$-property,
at integer orders \(p\geq2\) and at \(p=\infty\), under symmetry
when \(p\ne2\). 

Moreover, we give a geometric proof of the higher-dimensional form of
the Shannon entropy conjecture of Madiman and Kontoyiannis. Our
framework uses Ball's bodies to reduce the problem to uniform
distributions on convex bodies.
In the discrete setting, we use majorization to prove the sharp
analogue for integer-valued log-concave random variables.
\end{abstract}
\maketitle
\begingroup
\setlength{\parskip}{0pt}
\linespread{1.3}\selectfont
\tableofcontents
\endgroup

\section{Introduction}

Geometric inequalities often admit two related extensions. In a
\emph{functional lifting}, convex bodies are replaced by log-concave
functions and volume by integration. In an \emph{entropic lifting},
one instead studies random vectors and replaces logarithmic volume
by entropy.

For a random vector \(X\in\R^n\) with density \(f\), its R\'enyi
entropy of order \(p\in(0,1)\cup(1,\infty)\) is defined by
\[
h_p(X)=\frac{1}{1-p}\log\int_{\R^n}f(x)^p\,dx.
\]
The limiting orders are
\[
h_0(X)=\log|\{f>0\}|_n,\qquad
h_1(X)=h(X)=-\int_{\R^n}f\log f\,dx,\qquad
h_\infty(X)=-\log\|f\|_\infty,
\]
where \(h\) denotes Shannon differential entropy and \(0\log0=0\).

The correspondence between logarithmic volume and entropy is exact
for a uniform random vector \(U_K\) on a convex body
\(K\subset\R^n\), since
\[
h_p(U_K)=\log|K|_n,\qquad 0\leq p\leq\infty.
\]
Addition of independent random vectors supplies the probabilistic
counterpart of Minkowski addition. The survey
\cite{MadimanMelbourneXu2017} develops these connections between
convex geometry and information theory.
\subsection{Rogers--Shephard inequalities}
Among the best-known inequalities in convex geometry is the
Rogers--Shephard inequality \cite{RogersShephard1957}, which states
that, for a convex body \(K\subset\R^n\),
\begin{equation}
|K-K|_n
\leq
\binom{2n}{n}|K|_n.
\label{eq:classical-RS}
\end{equation}
Equality holds if and only if \(K\) is an \(n\)-dimensional
simplex. We recall the classical proof in Section~\ref{sec:digest}.

Historically, the first higher-order generalization of the
Rogers--Shephard inequality is due to Schneider. For an integer
\(r\geq1\), Schneider's \(r\)th-order difference body of \(K\) is
\begin{equation}
D_r(K)
:=
\left\{
(z_1,\ldots,z_r)\in(\R^n)^r:
K\cap\bigcap_{j=1}^r(K+z_j)\neq\varnothing
\right\}.
\label{eq:def-higher-order-body}
\end{equation}
Thus \(D_1(K)=K-K\). Schneider \cite{Schneider1970} proved that
\begin{equation}
|D_r(K)|_{nr}
\leq
\binom{(r+1)n}{n}|K|_n^r,
\label{eq:higher-order-geometric-RS}
\end{equation}
with equality if and only if \(K\) is a simplex.

The unbalanced Rogers--Shephard conjecture of Artstein-Avidan and
Putterman \cite{ArtsteinAvidanPutterman2025} states that, for each
\(\lambda\in(0,1)\), among convex bodies \(K\subset\R^n\) of fixed
positive volume, \(|\lambda K-(1-\lambda)K|_n\) is maximized
precisely by \(n\)-dimensional simplices. The conjectured upper bound follows from Kotrbat\'y and Mouamine's
proof of Godbersen's inequality \cite{KotrbatyMouamine2026}. They also
characterized equality in Godbersen's inequality among polytopes.
The subsequent equality results cited below give the full
characterization for convex bodies.

Fry\v{s} and Kotrbat\'y \cite{FrysKotrbaty2026} subsequently
proposed a higher-order generalization of the unbalanced
Rogers--Shephard conjecture. To state it, for \(r\geq1\), write
\(\Delta_r x=(x,\ldots,x)\in(\R^n)^r\),
and let \(\iota_j:\R^n\to(\R^n)^r\) be the embedding into the
\(j\)th coordinate block. For positive weights
\(\ba=(a_0,\ldots,a_r)\), define
\begin{equation}
D_r^{\ba}K
:=a_0\Delta_rK-\sum_{j=1}^r a_j\iota_jK.
\label{eq:weighted-body}
\end{equation}
They conjectured that
\begin{equation}
\frac{|D_r^{\ba}K|_{nr}}{|K|_n^r}
\leq
\frac{|D_r^{\ba}S_n|_{nr}}{|S_n|_n^r},
\label{eq:geometric-weighted-conjecture}
\end{equation}
where \(S_n\) is an \(n\)-dimensional simplex, with equality if
and only if \(K\) is a simplex; see
\cite[Conjecture 7.7]{FrysKotrbaty2026}.

This higher-order conjecture, including its equality cases,
was subsequently resolved as a consequence of the proof of
the higher-order Godbersen conjecture by Fry\v{s}, Kotrbat\'y,
Mouamine, and Wang \cite[Theorem~1.5]{FrysKotrbatyMouamineWang2026}.
The full equality characterizations in both the classical and
higher-order Godbersen inequalities were also obtained
independently by Friedland, Putterman, and Szusterman
\cite[Theorems~3 and~5]{FriedlandPuttermanSzusterman2026}.

\subsection[Functional liftings]{Functional liftings of~\eqref{eq:classical-RS}}
Functional Rogers--Shephard inequalities have been developed in
several forms. Colesanti \cite{Colesanti2006} introduced a functional
analogue of the difference body and proved a sharp integral
inequality, including its equality cases. Alonso-Guti\'errez,
Gonz\'alez Merino, Jim\'enez, and Villa
\cite{AlonsoGutierrezEtAl2016} obtained further sharp functional
extensions through convolution bodies of log-concave functions,
also characterizing the equality cases. For further functional
extensions, see \cite{ArtsteinAvidanEinhornFlorentinOstrover2015}.

\subsection[Entropic liftings]{Entropic liftings of~\eqref{eq:classical-RS}}
Inequality~\eqref{eq:classical-RS} has a R\'enyi entropy formulation
at order zero. For independent
random vectors \(X,Y\) with a common density \(f\), positive almost
everywhere on a convex body \(K\subset\R^d\) and zero outside \(K\),
the Rogers--Shephard inequality says that
\[
    h_0(X-Y)\leq h_0(X)+\log\binom{2d}{d}.
\]
Since Stirling's formula gives
\[
    \log\binom{2d}{d}
    =d\log4-\frac12\log(\pi d)+o(1),
    \qquad d\to\infty,
\]
the best dimension-independent constant in a bound of the
form \(h_0(X-Y)-h_0(X)\leq d\log c\) is \(c=4\).

An entropic analogue of the Rogers--Shephard inequality was
pursued by Madiman and Kontoyiannis
\cite{MadimanKontoyiannis}. They conjectured that, for independent
real-valued random variables \(X,Y\) with a common log-concave
density,
\[
    h(X-Y)\leq h(X)+\log2,
\]
with equality if and only if \(X\) is a nondegenerate affine image
of a standard exponential random variable. In the same article,
they bounded the entropy increment for independent copies of a
log-concave random vector \(X\in\R^d\) by \(d\log 4\). Bobkov and
Madiman \cite{BobkovMadiman2013} improved this bound to \(d\log e\).

Melbourne and Tkocz \cite{MelbourneTkocz} formulated the
higher-dimensional version of the conjecture, with \(\log2\)
replaced by \(d\log2\), and proved its R\'enyi counterpart:
for independent log-concave random vectors \(X,Y\in\R^d\) with
the same distribution,
\[
    h_p(X-Y)\leq h_p(X)+d\log2,
    \qquad 2\leq p\leq\infty.
\]
The constant is sharp, with equality for products of exponential
distributions. For \(0<p<2\), they also proved
\[
    h_p(X-Y)\leq h_p(X)+d\frac{\log p}{p-1},
\]
where the quotient is interpreted as \(1\) at \(p=1\), recovering
the bound of Bobkov and Madiman. The proof relies on three facts:
the monotonicity of R\'enyi entropy, the sharp reverse comparison
under log-concavity, and the identity
\(h_{\infty}(X-X')=h_2(X)\) for independent copies \(X,X'\);
see \cite{MelbourneTkocz}.

A recent preprint \cite[Theorem~3]{HanZhanZhouZhu} includes a
proof of the sharp weighted entropic Rogers--Shephard inequality
for two copies and all R\'enyi orders \(p\in[1,\infty]\).
During the final preparations for this work, Fu and Li
\cite[Theorem~5.5]{FuLi2026} posted a preprint giving a bound
for weighted differences of independent log-concave random vectors
with possibly different laws as well as improved bounds for the sum $X+X'$.

\subsection{The discrete setting}\label{sec:discrete-introduction}

Let $X$ be an integer-valued random variable with probability
mass function $f(k)=\mathbb P(X=k)$. Its Shannon entropy is
\[
    H(X)=-\sum_{k\in\Z}f(k)\log f(k),
\]
where $0\log 0=0$. We also use the R\'enyi entropy of order $p$,
\[
    H_p(X)=\frac{1}{1-p}\log\sum_{k\in\Z}f(k)^p,
    \qquad 0<p<\infty,\quad p\ne1,
\]
with the conventions
\[
    H_0(X)=\log|\operatorname{supp}f|,\quad
    H_1(X)=H(X),\quad
    H_\infty(X)=-\log\|f\|_\infty.
\]

Melbourne and Tkocz \cite{MelbourneTkocz} also applied their
argument in the discrete setting, using the identity
\(H_\infty(X-X')=H_2(X)\) for any integer-valued random
variable \(X\) and an independent copy \(X'\).
They obtained the sharp constant \(\log 2\) at \(p=2\) and
\(p=\infty\) for log-concave probability mass functions.
At the time, the sharp reverse comparisons between finite
R\'enyi orders were conjectural for log-concave probability
mass functions that are monotone on their support.

Melbourne and Palafox-Castillo \cite{MelbournePalafoxCastillo2023}
established these comparisons through a discrete reversal
of Lyapunov's inequality and obtained \cite[Theorem~2.11]{MelbournePalafoxCastillo2023}
\[
    H_p(X-X')\leq H_p(X)+\log2,
    \qquad 2\leq p\leq\infty,
\]
whenever $X$ has a log-concave probability mass function
that is \emph{monotone} on its support. For the geometric
family \(\mathbb P(X_q=k)=(1-q)q^k\), \(k\geq0\), the entropy
increment tends to \(\log2\) as \(q\uparrow1\) for every
\(p\in[1,\infty]\) \cite{MelbourneTkocz,MelbournePalafoxCastillo2023}.

\section{Results}\label{sec:results}
\subsection{A geometric reduction for Shannon entropy}

In Section~\ref{sec:continuous-proofs}, we give a geometric proof
of the classical Shannon bound by reducing it to the case of
uniform distributions on convex bodies.

Our starting point is a representation of the entropy
of an independent linear combination of log-concave random
vectors as a limit of normalized entropies of linear
combinations of uniform random vectors. The associated
convex bodies are obtained from Ball's construction
applied to tensor powers of the original densities.

The following lemma provides the precise connection.

\begin{lemma}\label{lem:ball-body-approximation}
Let $X_1,\ldots,X_k$ be independent log-concave random
vectors in $\R^d$, with densities $f_i$ attaining
their maximum at the origin. For each integer $j\geq1$, set
\[
    B_{i,j}
    =
    e^{(h(X_i)-h_\infty(X_i))/d}
    K_{dj}(f_i^{\otimes j}),
    \qquad 1\leq i\leq k,
\]
where \(f_i^{\otimes j}(x_1,\ldots,x_j)=\prod_{\ell=1}^j f_i(x_\ell)\)
is the \(j\)-fold product density, and \(K_q(f)\) denotes
Ball's body associated with \(f\).

Let $U_{1,j},\ldots,U_{k,j}$ be independent random vectors
uniformly distributed on $B_{1,j},\ldots,B_{k,j}$,
respectively. Then
\[
    \lim_{j\to\infty}\frac1j
    h\left(\sum_{i=1}^k a_iU_{i,j}\right)
    =
    h\left(\sum_{i=1}^k a_iX_i\right)
\]
for every $a_1,\ldots,a_k\in\R$, not all zero.
Moreover, $h(U_{i,j})=jh(X_i)$ for every $i$ and $j$.
\end{lemma}

In particular, if $X'$ is an independent copy of $X$,
the lemma gives
\begin{equation}\label{eq:entropy-increment-reduction}
    h(X-X')-h(X)
    =
    \lim_{j\to\infty}
    \frac{h(U_j-U_j')-h(U_j)}{j},
\end{equation}
where $U_j,U_j'$ are independent and uniformly distributed
on the same convex body $B_j\subset\R^{dj}$.
Thus, bounding the entropy increment for general
log-concave random vectors reduces to obtaining suitable
bounds for differences of uniform random vectors in
increasing dimensions.

\begin{theorem}\label{thm:uniform-renyi-rogers-shephard}
Let $U,U'$ be independent random vectors uniformly
distributed on a convex body $K\subset\R^N$.
Then, for every $p>1$,
\[
    h_p(U-U')-h_p(U)
    \leq
    \frac{1}{p-1}
    \log
    \frac{\binom{(p+1)N}{N}}{\binom{2N}{N}}.
\]
Equality holds when $K$ is a simplex. Letting $p\downarrow1$
gives the Shannon bound.
\end{theorem}

Applying this Shannon bound with \(N=dj\) in
\eqref{eq:entropy-increment-reduction} gives the
higher-dimensional form of the entropic Rogers--Shephard
conjecture of Madiman and Kontoyiannis \cite{MadimanKontoyiannis}.

\begin{theorem}\label{thm:shannon-rogers-shephard}
Let $X$ be a random vector with a log-concave probability
density on $\R^d$, and let $X'$ be an independent
copy of $X$. Then
\[
    h(X-X')\leq h(X)+d\log2.
\]
The constant $d\log2$ is sharp. Equality holds for vectors
with independent standard exponential coordinates and for
their invertible affine images.
\end{theorem}

Section~\ref{sec:digest} revisits the geometric Rogers--Shephard
inequality. In Section~\ref{sec:entropic-digestion}, we present a
digestion of the proof in \cite[Theorem~3]{HanZhanZhouZhu} and
highlight its connections with the classical geometric proof. We
extend these ideas in Section~\ref{sec:generalized-proofs}.

\subsection{Linear images and weighted higher-order differences}

Let $X_1,\dots,X_m$ be independent copies of a log-concave random
vector $X$ in $\R^d$ with density $f$. Let $A=(a_{ij})\in\R^{r\times m}$
have rank $r$, and write
\[
\cA(X)=\Bigl(\sum_{j=1}^m a_{ij}X_j\Bigr)_{i=1}^r
\]
for the image of $(X_1,\ldots,X_m)$ under $\cA=A\otimes I_d$.
When $m=r+1$, let $A_{\widehat j}$ denote the matrix obtained
by deleting the $j$th column of $A$.

\begin{theorem}\label{thm:sharp}
Let $m=r+1$ and assume that $\ker A$ is generated by a
nonnegative vector. Then, for every $p\in[1,\infty]$,
\[
h_p(\cA(X))-r\,h_p(X)\le d\log\sum_{j=1}^{r+1}|\det A_{\widehat j}|,
\]
with equality when $X$ has i.i.d.\ standard exponential coordinates.
\end{theorem}
Theorem~\ref{thm:sharp} gives the entropic counterpart of the weighted
higher-order Rogers--Shephard inequality
\eqref{eq:geometric-weighted-conjecture}. The geometric inequality
can be expressed in terms of R\'enyi entropy at order zero.
If $X$ is uniform on a convex body $K\subset\R^d$ and $g$ is
the density of
\[
    \cD^r_a(X)
    =
    (a_0X_0-a_1X_1,\ldots,a_0X_0-a_rX_r),
\]
then the closed support of $g$ is $D_r^{\mathbf a}K$, the image
of $K^{r+1}$ under the weighted difference map. Hence
\[
    h_0\bigl(\cD^r_a(X)\bigr)-r h_0(X)
    =
    \log\frac{|D_r^{\mathbf a}K|_{dr}}{|K|_d^r}.
\]
If $U_S$ is uniform on a $d$-dimensional simplex $S$, the
geometric inequality therefore reads
\[
    h_0\bigl(\cD^r_a(X)\bigr)-r h_0(X)
    \leq
    h_0\bigl(\cD^r_a(U_S)\bigr)-r h_0(U_S).
\]
This formulation motivates the following corollary, which bounds
the corresponding entropy difference for log-concave random vectors
at every R\'enyi order $p\in[1,\infty]$. Equality holds for vectors
with independent standard exponential coordinates.
\begin{corollary}\label{cor:diff}
Let $X_0,\ldots,X_r$ be independent copies of a log-concave
random vector $X$ in $\R^d$. For $a=(a_0,\ldots,a_r)\in(0,\infty)^{r+1}$,
\[
    h_p(\cD^r_a(X))
    \leq
    r h_p(X)+d\log\left(
        \sum_{j=0}^r\prod_{\substack{0\leq i\leq r\\ i\ne j}}a_i
    \right),
    \qquad p\in[1,\infty],
\]
with equality when $X$ has independent standard exponential
coordinates. For $a=(1,\ldots,1)$, the constant is $d\log(r+1)$.
We write $\cD^r(X)$ for this unit-weight difference.
\end{corollary}
\begin{proof}[Proof of Corollary~\ref{cor:diff}]
Let $A$ be the $r\times(r+1)$ matrix whose $j$th row has entries
$a_{j-1}$ and $-a_j$ in columns $j-1$ and $j$, respectively,
and zeros elsewhere. Here the rows are indexed by $1,\ldots,r$
and the columns by $0,\ldots,r$. Thus
\[
    \cA(X)=(A\otimes I_d)(X_0,\ldots,X_r)
    =(a_{j-1}X_{j-1}-a_jX_j)_{j=1}^r.
\]
Deleting column $j$ leaves two triangular diagonal blocks.
The first has diagonal entries $a_0,\ldots,a_{j-1}$ and the
second has diagonal entries $-a_{j+1},\ldots,-a_r$. Hence
\[
    \det A_{\widehat j}
    =(-1)^{r-j}\prod_{i\ne j}a_i,
    \qquad 0\leq j\leq r.
\]
In particular, $A$ has rank $r$ and the signed maximal minors
$(-1)^j\det A_{\widehat j}$ all have sign $(-1)^r$.
Theorem~\ref{thm:sharp} therefore applies to $\cA(X)$. The
cumulative-sum map $T(u)=\left(\sum_{k=1}^j u_k\right)_{j=1}^r$
has absolute Jacobian determinant one and sends $\cA(X)$ to
$(a_0X_0-a_jX_j)_{j=1}^r$. The affine transformation rule
\eqref{eq:affine-entropy} gives the claim.
\end{proof}
\begin{corollary}
To recover the special cases of Corollary~\ref{cor:diff}, set
$C_r(\mathbf a)=\sum_{i=0}^r\prod_{j\ne i}a_j$. When $r=1$,
this gives $C_1(a_0,a_1)=a_0+a_1$. Taking
$(a_0,a_1)=(\lambda,1-\lambda)$ with $0<\lambda<1$ yields the
unbalanced inequality
\[
    h_p\bigl(\lambda X_0-(1-\lambda)X_1\bigr)\leq h_p(X).
\]
For unit weights $\mathbf a=(1,\ldots,1)$, each of the $r+1$
terms in $C_r(\mathbf a)$ equals one. Writing $\cD^r(X)$
for the unit-weight difference, we obtain the higher-order
inequality
\[
    h_p\bigl(\cD^r(X)\bigr)
    \leq r h_p(X)+d\log(r+1).
\]
Setting $r=1$ in the unit-weight case gives the classical
entropic Rogers--Shephard inequality
\[
    h_p(X_0-X_1)\leq h_p(X)+d\log 2.
\]
All three bounds are sharp for every $p\in[1,\infty]$.
\end{corollary}

\subsection{Consequences of the log-Brunn--Minkowski inequality}\label{sec:log-bm-results}

The log-Brunn--Minkowski inequality for origin-symmetric convex
bodies, conjectured in \cite{BLYZ12}, and recently had an (undigested) proof \cite[Theorem~1.1]{OAI26}. It states that for any
origin-symmetric convex bodies $K,L\subset\R^n$ and any
$\theta\in[0,1]$,
\[
|(1-\theta)\cdot K+_0\theta\cdot L|\ge|K|^{1-\theta}|L|^{\theta},
\qquad 0\leq\theta\leq1,
\]
where the logarithmic sum $(1-\theta)\cdot K+_0\theta\cdot L$
is the intersection of the half-spaces with outer unit normals $u$
and support bounds $h_K(u)^{1-\theta}h_L(u)^\theta$.
Here $h_K$ and $h_L$ denote the support functions of $K$ and $L$.

The following lemma, is an easy consequence, and gives the dilation comparison for several
potentials and linear maps. 

\begin{lemma}\label{lem:multi}
Let $V_1,\dots,V_m$ be even, convex, lower semicontinuous functions
that are finite near $0$ and satisfy $V_i(0)=0$. Let $L_1,\dots,L_m$
be linear maps with domain $\R^n$. If the integral below is finite,
then the function
\[
(t_1,\dots,t_m)\longmapsto\log\int_{\R^n}\exp\Bigl(-\sum_{i=1}^mV_i\bigl(e^{t_i}L_ix\bigr)\Bigr)dx
\]
is concave.
\end{lemma}

With $m=2$ and $V_2$ equal to the convex indicator of a
symmetric convex body $K$ (zero on $K$ and $+\infty$ outside $K$),
Lemma~\ref{lem:multi} gives the $B$-property. For an even
log-concave measure $\mu$, the map $\sigma\mapsto\mu(e^\sigma K)$
is log-concave. The Gaussian case is due to Cordero-Erausquin,
Fradelizi, and Maurey \cite{CFM04}. Saroglou
\cite[Theorem~3.1]{Sar16} proved
the transfer from the log-Brunn--Minkowski inequality for volume
to the corresponding inequality for even log-concave measures. For background on the $B$-property and its connection with the
log-Brunn--Minkowski inequality, see
\cite[Section~8.7]{BoroczkyFigalliRamos2026}.

For Lebesgue measure, the $B$-property states that
$t\mapsto |e^tK|$ is log-concave. Equivalently,
$t\mapsto h_0(e^tU_K)$ is concave, where $U_K$ is uniformly
distributed on $K$. An entropic lifting of this statement
would ask whether $t\mapsto h_p(e^tX)$ is concave for every
random vector $X$ with a log-concave density. But the later is just $h_p(X)+tn$ that is clearly affine. If $\mu \sim X$ has an even log-concave density then $$\log \mu (e^tK)=nt+\log| K|-h_{\infty}(X+e^tU_K).$$ Thus, the concavity of $\log \mu (e^tK)$ is exaclty the convexity of $h_{\infty}(X+e^tU_K).$

\begin{theorem}[Entropic \(B\)-theorem]\label{thm:B}
For each $i$, let $X_i$ be a symmetric log-concave random vector in
$\R^{d_i}$, with the $X_i$ independent. Let $T_i:\R^{d_i}\to\R^n$
be linear maps such that $Y_t=\sum_ie^{t_i}T_iX_i$ is
full-dimensional. Then $t\mapsto h_p(Y_t)$ is convex for every
$p\in\{2,3,\dots\}\cup\{\infty\}$. The case $p=2$ holds without
the symmetry hypothesis.
\end{theorem}

\begin{corollary}\label{cor:B}
Let $X$ be log-concave in $\R^d$, with independent copies $X_i$,
and let $p\in\{2,3,\dots\}\cup\{\infty\}$. Assume that $X$ is
symmetric when $p\neq2$.
\begin{enumerate}
\item[(a)] For positive weight vectors $a,b$ and $\theta\in[0,1]$,
where powers and products of the weight vectors are taken
coordinatewise, we have
\[
h_p(\cD^r_{a^{1-\theta}b^{\theta}}(X))
\le(1-\theta)h_p(\cD^r_a(X))+\theta\,h_p(\cD^r_b(X)).
\]
\item[(b)] For a fixed product of the coefficients, equal
coefficients minimize the entropy. The resulting bounds are
\[
\begin{aligned}
h_p(\cD^r_a(X))&\ge h_p(\cD^r(X))+\frac{rd}{r+1}\sum_j\log a_j,\\
h_p\Bigl(\sum_{i=1}^ma_iX_i\Bigr)&\ge h_p\Bigl(\sum_{i=1}^mX_i\Bigr)+\frac dm\sum_i\log a_i .
\end{aligned}
\]
\end{enumerate}
\end{corollary}

\begin{proposition}\label{prop:approx}
In the setting of Theorem~\ref{thm:B}, let $p=k+\alpha$
with $k\in\mathbb N$ and $\alpha\in(0,1)$. Assume that the
$X_i$ are symmetric when $k\ge2$. For $\theta\in[0,1]$ and
$t,t'\in\R^m$, we have
\[
h_p(Y_{(1-\theta)t+\theta t'})\le(1-\theta)h_p(Y_t)+\theta\,h_p(Y_{t'})+\frac{n}{p-1}\log\frac{p}{k^{1-\alpha}(k+1)^{\alpha}},
\]
and, letting $p\downarrow1$, without symmetry,
\[
h(Y_{(1-\theta)t+\theta t'})\le(1-\theta)h(Y_t)+\theta\,h(Y_{t'})+n(1-\log2).
\]
\end{proposition}

\subsection{The discrete inequality}

In the discrete setting, a majorization argument gives the
sharp inequality for every
R\'enyi order \(p\in[1,\infty]\) for all log-concave
probability mass functions.

\begin{theorem}\label{thm:discrete-rogers-shephard}
Let $X$ be an integer-valued random variable with a
log-concave probability mass function, and let $X'$
be an independent copy of $X$. Then
\[
    H_p(X-X')\leq H_p(X)+\log2,
    \qquad 1\leq p\leq\infty.
\]
The constant $\log2$ is sharp for every such order.
\end{theorem}

The proof is given in Section~\ref{sec:discrete-proofs}.
Sharpness follows from the geometric family discussed in
Section~\ref{sec:discrete-introduction}.

\begin{remark}
This is the best we can hope so in the sense of higher orders. Indeed, the normalized unbalanced inequality can fail for discrete
random variables. Let $X,X'$ be independent Bernoulli random
variables with parameter $1/2$ and take $\lambda=1/3$. The
four values of $\lambda X-(1-\lambda)X'$ have equal mass, so
\[
    H_p\bigl(\lambda X-(1-\lambda)X'\bigr)
    =2\log2
    >\log2
    =H_p(X),
    \qquad 1\leq p\leq\infty.
\]
\end{remark}
\section{Preliminaries}\label{sec:prem}
We write \(|A|\) for the Lebesgue measure of a measurable set
\(A\) in its ambient Euclidean space, with a subscript when we
wish to specify the dimension, and for cardinality in the discrete
setting. Integrals over Euclidean spaces are with
respect to Lebesgue measure unless specified otherwise. For
integers \(m\geq1\) and real \(x\geq m\), we use the binomial coefficient
\(\binom{x}{m}=x(x-1)\cdots(x-m+1)/m!\).

A measurable function \(f:\R^d\to[0,\infty)\) is called
log-concave if
\[
    f((1-t)x+ty)\geq f(x)^{1-t}f(y)^t,
    \qquad x,y\in\R^d,\quad t\in(0,1).
\]
For nonzero \(f\), this is equivalent to writing \(f=e^{-V}\),
where \(V:\R^d\to(-\infty,\infty]\) is a proper convex function,
with the convention \(e^{-\infty}=0\). In particular, the
positivity set \(\{f>0\}\) is convex. We use
\(\operatorname{supp}f=\overline{\{f>0\}}\) for its closed support.
Composition with an affine map preserves concavity. The following
theorem gives the preservation of log-concavity under integration.
\begin{theorem}[Pr\'ekopa's theorem \cite{Prekopa1973}]
\label{thm:prekopa}
Let $\Phi:\R^d\times\R^m\to[0,\infty)$
be measurable and jointly log-concave. Suppose that
\[
G(y):=\int_{\R^d}\Phi(x,y)\,dx
\]
is finite for every $y\in\R^m$.
Then $G$ is log-concave.
\end{theorem}
Integrable log-concave functions have exponential decay.
\begin{lemma}[{\cite[Lemma~10.6.1]{ArtsteinAvidanGiannopoulosMilman2015}}]
\label{lem:log-concave-decay}
Let $f:\R^d\to[0,\infty)$ be log-concave with
$0<\int_{\R^d}f(x)\,dx<\infty$. Then there exist constants
$A,B>0$, depending on $f$, such that
\[
f(x)\leq A e^{-B|x|},
\qquad x\in\R^d.
\]
In particular, every log-concave probability density satisfies
$f\in L^1(\R^d)\cap L^\infty(\R^d)$.
\end{lemma}

A log-concave random vector is understood to have a log-concave
Lebesgue density, so its distribution is full-dimensional.
We use upper semicontinuous representatives for log-concave
densities when choosing a maximizer. A maximum then exists by
Lemma~\ref{lem:log-concave-decay}. Independent products of log-concave random vectors are
log-concave. Moreover, if \(X\)
is log-concave in \(\R^d\) and \(T:\R^d\to\R^m\) is a surjective
linear map, then \(TX\) has a log-concave density by Pr\'ekopa's
theorem. Thus marginals, as well as sums and differences of
independent log-concave random vectors, are log-concave.

A convex body is a compact convex set $K\subset\R^d$
with nonempty interior. We write $\mathbf 1_K$ for its indicator
function.
For convex bodies $K,L\subset\R^d$, their Minkowski sum
and difference are
\[
K+L=\{x+y:x\in K,\ y\in L\},
\qquad
K-L=\{x-y:x\in K,\ y\in L\}.
\]
In particular, $K-K$ is a centrally symmetric convex body containing
the origin in its interior. For a convex body \(D\) with the
origin in its interior, we write
\(\|x\|_D=\inf\{t>0:x\in tD\}\) for its gauge and if  $0\in\operatorname{int}D$, its radial
function is $\rho_D(\theta)=\max\{r\geq0:r\theta\in D\},$ $\theta\in S^{d-1}.$ If $U_K$ is uniformly distributed on $K$,
then its density and R\'enyi entropies satisfy
\[
f_K=\frac{\mathbf 1_K}{|K|},
\qquad
h_p(U_K)=\log|K|,
\qquad p\in[0,\infty].
\]
This identity provides the basic link between volume inequalities
for convex bodies and entropy inequalities for random vectors.

For an invertible linear map \(A:\R^d\to\R^d\) and
\(b\in\R^d\), the affine transformation rule is
\begin{equation}\label{eq:affine-entropy}
    h_p(AX+b)=h_p(X)+\log|\det A|,
    \qquad 0\leq p\leq\infty,
\end{equation}
whenever the entropies are well-defined.

R\'enyi entropies are nonincreasing in their order, so
\begin{equation}
h_q(X)\leq h_p(X),
\qquad 0\leq p\leq q\leq\infty.
\label{eq:monotonicity}
\end{equation}
These properties follow from the definitions and H\"older's
inequality \cite{Renyi1961,MadimanMelbourneXu2017}.
Under log-concavity, Fradelizi, Madiman, and Wang's
normalized-moment theorem gives sharp reverse comparisons
between positive R\'enyi orders
\cite{FradeliziMadimanWang2016,MelbourneTkocz}.

The following standard property of perspective functions will be
used to construct jointly log-concave interpolations
\cite[Lemma~2.8]{FradeliziMadimanWang2016}.

\begin{lemma}[Perspective property]
\label{lem:perspective}
Let $V:\mathbb R^d\to\mathbb R\cup\{+\infty\}$ be convex.
Then its perspective
\[
(x,s)\longmapsto sV\left(\frac{x}{s}\right)
\]
is jointly convex on $\mathbb R^d\times(0,\infty)$.
\end{lemma}

We will also need the following theorem of Fradelizi, Madiman, and Wang
\cite[Theorem~2.9]{FradeliziMadimanWang2016}.

\begin{theorem}[Fradelizi--Madiman--Wang]
\label{thm:normalized-moments}
Let $f:\R^d\to[0,\infty)$ be log-concave and satisfy
$0<\int_{\R^d}f(x)\,dx<\infty$. Then the function
\[
s\longmapsto s^d\int_{\R^d}f(x)^s\,dx
\]
is finite, positive, and log-concave on $(0,\infty)$.
\end{theorem}

\subsection{Ball's bodies}
We recall a construction of Ball \cite{Ball1988} that
associates convex bodies with log-concave functions.
The construction records the radial moments of a function
in the radial function of a convex body, providing a useful
connection between log-concave measures and convex geometry.
For background, we refer to
\cite[Section~2.5]{BGVV2014}.

Let $f:\R^d\to[0,\infty)$ be an upper semicontinuous
log-concave function satisfying $f(0)>0$ and $0<\int_{\R^d}f(x)\,dx<\infty$. For every $q>0$, define
\begin{equation}\label{eq:ball-body-definition}
    K_q(f)
    :=
    \left\{
    x\in\R^d:
    q\int_0^\infty t^{q-1}f(tx)\,dt\geq f(0)
    \right\}.
\end{equation}
We use $q$ for the parameter of Ball's construction to
distinguish it from the R\'enyi order $p$.

The set $K_q(f)$ is star-shaped about the origin. Its radial
function is given by
\begin{equation}\label{eq:ball-body-radial}
    \rho_{K_q(f)}(\theta)^q
    =
    \frac{q}{f(0)}
    \int_0^\infty t^{q-1}f(t\theta)\,dt,
    \qquad \theta\in S^{d-1}.
\end{equation}
The following theorem, due to Ball, establishes its convexity.

\begin{theorem}[Ball \cite{Ball1988}]\label{thm:ball-convexity}
Under the preceding assumptions, $K_q(f)$ is a convex
body for every $q>0$.
\end{theorem}

The construction satisfies $K_q(cf)=K_q(f)$ for every $c>0$.
Moreover, if $K$ is a convex body containing the origin, then
$K_q(\mathbf 1_K)=K$. Thus Ball's construction recovers the
original body when applied to a uniform probability density.
If $f$ is even, then $K_q(f)$ is centrally symmetric.

The case $q=d$ is particularly useful because it relates
the integral of $f$ to the volume of $K_d(f)$.

\begin{lemma}\label{lem:ball-volume}
Under the preceding assumptions,
\begin{equation}\label{eq:ball-volume}
    |K_d(f)|
    =
    \frac{1}{f(0)}
    \int_{\R^d}f(x)\,dx.
\end{equation}
If $f$ is a probability density and $B=cK_d(f)$ for
some $c>0$, then
\begin{equation}\label{eq:ball-ray-identity}
    \int_0^{\rho_B(\theta)}t^{d-1}\,dt
    =
    |B|\int_0^\infty f(t\theta)t^{d-1}\,dt,
    \qquad \theta\in S^{d-1}.
\end{equation}
\end{lemma}
By polar integration, \eqref{eq:ball-ray-identity} gives equality
in distribution of $X/|X|$ and $U/|U|$, where $X$ has density $f$
and $U$ is uniform on $B$. This is the directional identity
use in Lemma~\ref{lem:ball-body-approximation}.

\subsection{Discrete log-concavity and majorization}

We use the definitions of discrete Shannon and R\'enyi entropy
given in the introduction. The same definitions apply to any
countably supported random variable by summing over its support.
For $a,b\in\R$ with $a\ne0$, the map $x\mapsto ax+b$
is injective and therefore preserves the probability masses. Hence
\[
    H(aX+b)=H(X),\qquad
    H_p(aX+b)=H_p(X),\quad 0\leq p\leq\infty.
\]
R\'enyi entropy is nonincreasing in its order, so
\[
    H_q(X)\leq H_p(X),\qquad 0\leq p\leq q\leq\infty.
\]
Melbourne and Palafox-Castillo proved a sharp reverse
comparison between positive R\'enyi orders for log-concave
probability mass functions that are monotone on their support
\cite{MelbournePalafoxCastillo2023}.

\begin{definition}
A sequence $f\colon\Z\to[0,\infty)$ is log-concave if
its support is an interval of integers and
\[
    f(k)^2\geq f(k-1)f(k+1),\qquad k\in\Z.
\]
An integer-valued random variable is log-concave if its
probability mass function is log-concave.
\end{definition}

We denote by $\ell^1(\Z)$ the space of absolutely
summable sequences on $\Z$ and use the terminology of
\cite[Section~II]{MelbourneTkocz} for majorization.

\begin{definition}
For a nonnegative sequence $u\in\ell^1(\Z)$, its
decreasing rearrangement $u^\downarrow=(u_i^\downarrow)_{i\geq1}$
is obtained by listing its positive entries in nonincreasing
order and appending zeros when there are finitely many.
\end{definition}

\begin{definition}
For nonnegative sequences $u,v\in\ell^1(\Z)$, we say
that $u$ majorizes $v$, and write $u\succ v$, if
\[
    \sum_{i=1}^{m}u_i^\downarrow
    \geq
    \sum_{i=1}^{m}v_i^\downarrow,
    \qquad m=1,2,\ldots,
\]
with equality in the limit as $m\to\infty$.
\end{definition}

Let $\mathcal P(\Z)$ denote the set of probability mass
functions on $\Z$.

\begin{definition}
A functional $\Phi$ on $\mathcal P(\Z)$ is
\emph{Schur-convex} if $u\succ v$ implies
$\Phi(u)\geq\Phi(v)$. It is \emph{Schur-concave} if
$-\Phi$ is Schur-convex.
\end{definition}

We use the countable form of Karamata's inequality
\cite{Karamata1932,MelbourneTkocz}.

\begin{theorem}\label{thm:discrete-karamata}
Let $u$ and $v$ be probability sequences with $u\succ v$.
If $\varphi\colon[0,1]\to\R$ is continuous and convex,
with $\varphi(0)=0$, then
\[
    \sum_{i\geq1}\varphi(u_i^\downarrow)
    \geq
    \sum_{i\geq1}\varphi(v_i^\downarrow),
\]
where the sums are understood in the extended sense.
\end{theorem}

\section{A reminder of the Rogers--Shephard inequalities}\label{sec:digest}

We recall the classical geometric proof of the  Rogers--Shephard inequality so that after we can draw the connections to the entropic argument. For background and
further details, we refer the reader to the excellent lecture notes of Rothvoss \cite{Rothvoss2025}
and for more holistic approach \cite{ArtsteinAvidanGiannopoulosMilman2015}.

\subsection{The geometric Rogers--Shephard inequality}

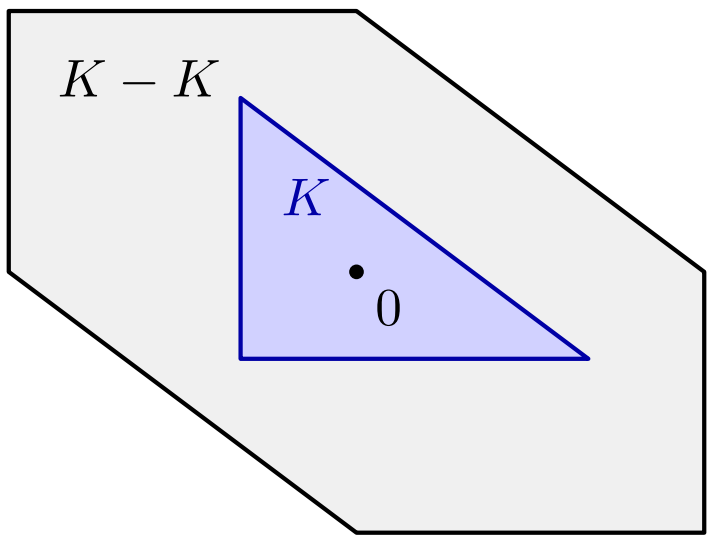
\begin{figure}[H]
\centering
\begin{tikzpicture}[scale=1.15,line join=round]
  \path[fill=gray!12,draw=black,thick]
    (2,0) -- (2,-1.5) -- (0,-1.5) -- (-2,0)
    -- (-2,1.5) -- (0,1.5) -- cycle;
  \path[fill=blue!18,draw=blue!65!black,thick]
    ({-2/3},-.5) -- ({4/3},-.5) -- ({-2/3},1) -- cycle;
  \node at (-1.25,1.1) {$K-K$};
  \node[text=blue!65!black] at (-.29,.43) {$K$};
  \fill (0,0) circle (1.2pt) node[below right] {$0$};
\end{tikzpicture}
\caption{A triangle $K$ and its centrally symmetric difference body $D=K-K$.}
\label{fig:rs-difference-body}
\end{figure}

\begin{figure}[H]
\centering
\begin{tikzpicture}[scale=1.3,>=stealth,line join=round]
  \def\Kshape{(-1.5,-.4) -- (-.8,1.1) -- (.7,1.25)
    -- (1.5,.1) -- (.6,-1.1) -- cycle}

  \path[fill=gray!12] \Kshape;
  \begin{scope}[shift={(1.6,.5)}]
    \path[fill=gray!12] \Kshape;
  \end{scope}

  \begin{scope}
    \clip \Kshape;
    \begin{scope}[shift={(1.6,.5)}]
      \path[pattern=north west lines,
            pattern color=blue!70!black] \Kshape;
    \end{scope}
  \end{scope}

  \draw[black,thick] \Kshape;
  \begin{scope}[shift={(1.6,.5)}]
    \draw[black,thick] \Kshape;
  \end{scope}

  \draw[->,thick,shorten >=3pt] (0,0) -- (1.6,.5)
    node[midway,below,fill=white,inner sep=1pt] {$x$};
  \fill (0,0) circle (1.4pt) node[below left] {$0$};
  \fill (1.6,.5) circle (1.4pt);

  \node[above left] at (-.8,1.1) {$K$};
  \node[above] at (2.3,1.82) {$x+K$};
\end{tikzpicture}
\caption{The hatched region is the overlap $K\cap(x+K)$.}
\label{fig:difference-overlap}
\end{figure}
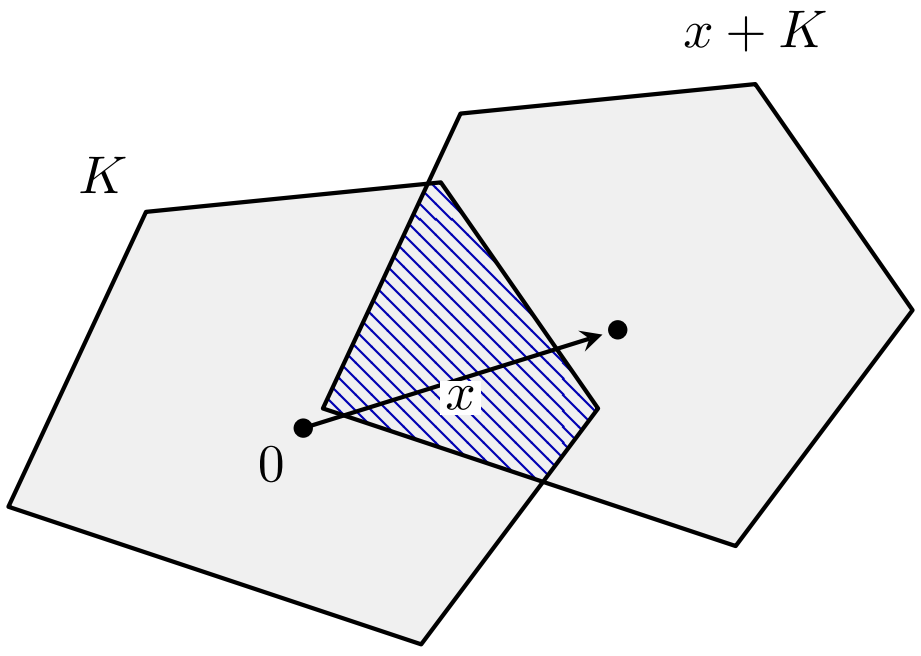

Let $K\subset\mathbb R^d$ be a convex body and set $D=K-K$
(see Figure~\ref{fig:rs-difference-body}).
Consider the overlap function $F(x)=|K\cap(x+K)|_d$, illustrated
in Figure~\ref{fig:difference-overlap}. This volume is proportional
to the volume of a $d$-dimensional section of $K\times K$. The
closed support of $F$ is $D$.

Brunn's concavity principle gives the following property of the
overlap function \cite[Lemma~1.34]{Rothvoss2025}.
\begin{lemma}\label{lem:rs-overlap}
The function $x\mapsto F^{1/d}(x)$ is concave on $D$.
It satisfies $F(0)=|K|_d$ and $F=0$ on the boundary of $D$.
\end{lemma}

\begin{figure}[H]
\centering
\begin{tikzpicture}[scale=1.35,>=stealth,line join=round]
  \draw[fill=gray!12,draw=black,thick]
    (-2,0) -- (-1,1) -- (1,1) -- (2,0)
    -- (1,-1) -- (-1,-1) -- cycle;
  \node at (-1.25,0) {$A$};

  \coordinate (O) at (0,0);
  \coordinate (T) at (.96,.28);
  \coordinate (B) at ({48/31},{14/31});

  \draw[->,thick] (O) -- (T)
    node[pos=.65,above=3pt] {$\theta$};
  \draw[densely dotted,thick] (T) -- (B);
  \fill (O) circle (1.5pt) node[left=3pt] {$0$};

  \draw[blue!70!black,decorate,
        decoration={brace,mirror,amplitude=4pt,raise=5pt}]
    (O) -- (B)
    node[midway,below=12pt] {$\rho_A(\theta)$};
\end{tikzpicture}
\caption{For a unit direction $\theta$, the radial function
$\rho_A(\theta)$ is the distance from the origin to the boundary
of $A$ along the ray in direction $\theta$.}
\label{fig:radial-function}
\end{figure}
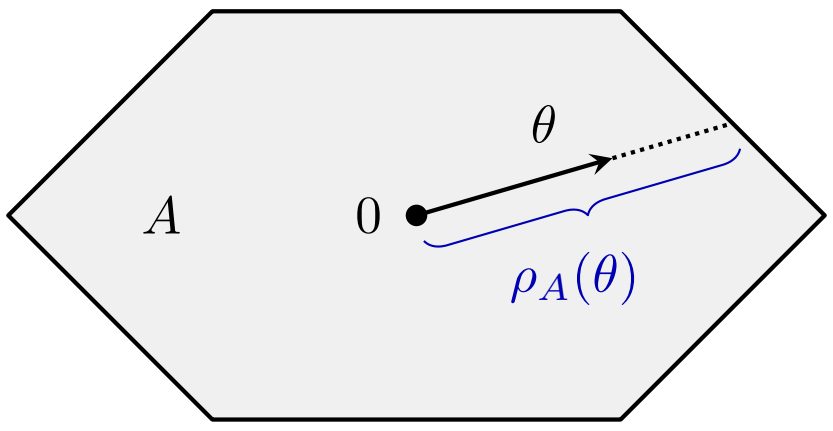
We recall the upper bound in the Rogers--Shephard inequality
\cite{RogersShephard1957}. The Brunn--Minkowski inequality gives
the corresponding lower bound
\cite{ArtsteinAvidanGiannopoulosMilman2015}.
\begin{theorem}[Rogers--Shephard]\label{thm:rs-geometric}
For every convex body $K\subset\mathbb R^d$,
\[
 |K-K|\leq \binom{2d}{d}|K|.
\]
\end{theorem}

Set $D=K-K$ and
\[
F(x)=|K\cap(x+K)|,\qquad x\in D.
\]
The proof of Theorem~\ref{thm:rs-geometric} uses the following three
steps.

\noindent\textbf{Step 1: The overlap identity.}

We first express $|K|^2$ as the integral of the overlap function.
By Tonelli's theorem and translation invariance,
\begin{align*}
|K|^2
&=\int_D F(x)\,dx,
\end{align*}
where $F(x)=
\int_{\mathbb R^d}\mathbf 1_K(y)\mathbf 1_K(y-x)\,dy
$ is the overlap function.
This identity gives an exact value for the integral that we
will now bound from below.

\noindent\textbf{Step 2: The chord comparison.}

By Lemma~\ref{lem:rs-overlap}, the function $F^{1/d}$ is
concave on $D$. Fix a direction $\theta\in S^{d-1}$.
Along the ray in direction $\theta$, its endpoint values are $F(0)^{1/d}=|K|^{1/d},$ and $F\bigl(\rho_D(\theta)\theta\bigr)^{1/d}=0.$

Concavity therefore places the graph of $F^{1/d}$ above
the chord joining these endpoint values. Thus
\[
F(r\theta)^{1/d}
\geq
G(r\theta):=
|K|^{1/d}\left(1-\frac{r}{\rho_D(\theta)}\right),
\qquad
0\leq r\leq\rho_D(\theta).
\]
This comparison gives
\[
F(x)\geq G(x)^d,\qquad x\in D.
\]

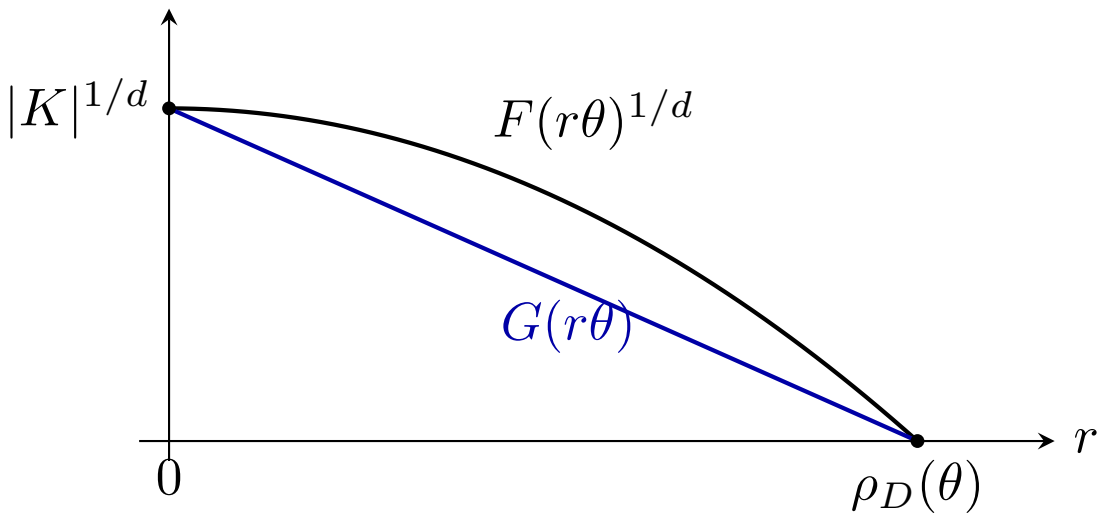
\begin{figure}[H]
\centering
\begin{tikzpicture}[x=1.65cm,y=2.2cm,>=stealth]
  \draw[->] (-.12,0) -- (3.55,0) node[right] {$r$};
  \draw[->] (0,-.06) -- (0,1.3);

  \draw[black,thick,domain=0:3,samples=60,variable=\rr]
    plot ({\rr},{1-(\rr/3)^2});

  \draw[blue!65!black,thick] (0,1) -- (3,0);

  \fill (0,1) circle (1.3pt);
  \fill (3,0) circle (1.3pt);

  \node[left] at (0,1) {$|K|^{1/d}$};
  \node[below] at (0,0) {$0$};
  \node[below] at (3,0) {$\rho_D(\theta)$};

  \node[above right,inner sep=2pt]
    at (1.25,.84) {$F(r\theta)^{1/d}$};

  \node[blue!65!black,below,inner sep=2pt]
    at (1.6,.46) {$G(r\theta)$};
\end{tikzpicture}
\caption{The chord comparison along a fixed ray.}
\label{fig:rs-chord}
\end{figure}

\noindent\textbf{Step 3: Integration and conclusion.}\par\nobreak

We integrate the pointwise comparison. Using polar coordinates and a substitution, we obtain
\begin{align*}
\int_D F(x)\,dx
&\geq \int_D G(x)^d\,dx  =
\frac{|K|\,|D|}{\binom{2d}{d}}
\end{align*}
Combining this estimate with the overlap identity gives the claimed
upper bound.

\section{A geometric proof of the classical Shannon inequality}\label{sec:continuous-proofs}

\subsection{Approximation by Ball's bodies}

\begin{proof}[Proof of Lemma~\ref{lem:ball-body-approximation}]
Let $g_j$ and $g$ denote the densities of $\sum_i a_iU_{i,j}$
and $\sum_i a_iX_i$, respectively. We first record the entropy
comparison that will allow us to compare these two laws.

\begin{claim}
Let $p_j$ be a log-concave probability density on $\R^{dj}$.
If $q_j$ is a probability density and $q_j\leq M_jp_j$ for some
$M_j$ with $\log M_j=o(j)$, then
\[
    h(q_j)=h(p_j)+o(j).
\]
\end{claim}

\begin{proof}[Proof of the claim]
Fix $0<t<1/2$. Integrating
$q_j^{1\pm t}\leq M_j^{1\pm t}p_j^{1\pm t}$ and using
monotonicity of R\'enyi entropy for $q_j$ gives
\[
    h_{1+t}(p_j)-\frac{1+t}{t}\log M_j
    \leq h(q_j)
    \leq h_{1-t}(p_j)+\frac{1-t}{t}\log M_j.
\]
Taking the tangent at $s=1$ to the concave function
\[
    s\longmapsto
    \log\left(s^{dj}\int_{\R^{dj}}p_j^s\right)
\]
gives $|h_{1\pm t}(p_j)-h(p_j)|\leq C djt$, where $C$
is an absolute constant \cite{FradeliziMadimanWang2016}.
Consequently, for each fixed $t$,
\[
    \limsup_{j\to\infty}\frac{|h(q_j)-h(p_j)|}{j}
    \leq Cd t.
\]
Letting $t\downarrow0$ proves the claim.
\end{proof}

We will construct a probability density $w_j$ on $\R^{dj}$
that is bounded above by both $g_j$ and $g^{\otimes j}$ up to
factors of order $e^{o(j)}$.

First fix an index $i$ and write $F=f_i^{\otimes j}$,
$B=B_{i,j}$, and $N=dj$. The volume formula for Ball's bodies
gives
\[
    |B|
    =e^{j(h(X_i)-h_\infty(X_i))}\frac{1}{F(0)}
    =e^{jh(X_i)}.
\]
In particular, $h(U_{i,j})=\log|B|=jh(X_i)$. The radial
identity for $B$ reads
\[
    \int_0^{\rho_B(\theta)}s^{N-1}\,ds
    =
    |B|\int_0^\infty F(s\theta)s^{N-1}\,ds,
    \qquad \theta\in S^{N-1}.
\]
We now consider some sets where $F$ is close to the uniform on $B$. Choose $\varepsilon_j\downarrow0$ sufficiently slowly that
the sets
\[
    L=\{F\geq |B|^{-1}e^{-j\varepsilon_j}\},
    \qquad
    A=L\cap\{F\leq |B|^{-1}e^{j\varepsilon_j}\}
\]
satisfy $\int_A F\geq1/2$ for all sufficiently large $j$.  This follows from the law of large numbers applied to
$-\log f_i(X_i)$ and the same sequence $\varepsilon_j$ can be
used for all $i$..  Indeed, notice that $x\in A$ is equivalent to $$\left|-\frac{1}{j}\log F(x)-h(X_i)\right|\leq \e_j\label{clt},$$ where $F(X_{i,1},\ldots,X_{i,j})=\sum_{l=1}^j \log f_i(X_{i,l}),$ for $X_{i,l}$ i.i.d copies of $X_i$.

Fix $\theta\in S^{N-1}$. Since $B$ and $L$ are star-shaped
about the origin, their intersection along the ray in direction
$\theta$ is the shorter of the two radial intervals. Thus
\[
    \int_0^{\rho_{B\cap L}(\theta)}s^{N-1}\,ds
    =
    \min\left\{
        \int_0^{\rho_B(\theta)}s^{N-1}\,ds,\,
        \int_0^{\rho_L(\theta)}s^{N-1}\,ds
    \right\}.
\]

The radial identity for $B$ gives
\begin{align*}
    \int_0^{\rho_B(\theta)}s^{N-1}\,ds
    &=
    |B|\int_0^\infty F(s\theta)s^{N-1}\,ds\\
    &\geq
    |B|\int_0^\infty \mathbf 1_A(s\theta)F(s\theta)s^{N-1}\,ds\\
    &\geq
    |B|e^{-j\varepsilon_j}
    \int_0^\infty \mathbf 1_A(s\theta)F(s\theta)s^{N-1}\,ds.
\end{align*}
In the first inequality we restrict the integral to the part of the
ray in $A$. The second uses $e^{-j\varepsilon_j}\leq 1$.

For $L$, we use that $A\subseteq L$ and that
$F\leq |B|^{-1}e^{j\varepsilon_j}$ on $A$. These give
\begin{align*}
    \int_0^{\rho_L(\theta)}s^{N-1}\,ds
    &=
    \int_0^\infty \mathbf 1_L(s\theta)s^{N-1}\,ds\\
    &\geq
    \int_0^\infty \mathbf 1_A(s\theta)s^{N-1}\,ds\\
    &\geq
    |B|e^{-j\varepsilon_j}
    \int_0^\infty \mathbf 1_A(s\theta)F(s\theta)s^{N-1}\,ds.
\end{align*}
The last inequality follows pointwise from
$|B|e^{-j\varepsilon_j}F\leq 1$ on $A$.

Both radial integrals therefore satisfy the same lower bound,
so their minimum does as well. Integrating over $\theta$ and
using polar coordinates, we obtain
\begin{align*}
    |B\cap L|
    &=
    \int_{S^{N-1}}\int_0^{\rho_{B\cap L}(\theta)}
    s^{N-1}\,ds\,d\sigma(\theta)\\
    &\geq
    |B|e^{-j\varepsilon_j}
    \int_{S^{N-1}}\int_0^\infty
    \mathbf 1_A(s\theta)F(s\theta)s^{N-1}\,ds\,d\sigma(\theta)\\
    &=
    |B|e^{-j\varepsilon_j}\int_A F(x)\,dx\\
    &\geq \frac12 e^{-j\varepsilon_j}|B|.
\end{align*}
Let $u_{i,j}$ be the uniform density on $B$ and $v_{i,j}$
the uniform density on $B\cap L$. The volume bound and the
lower bound on $F$ on $L$ give
\[
    v_{i,j}\leq 2e^{j\varepsilon_j}u_{i,j},
    \qquad
    v_{i,j}\leq 2e^{2j\varepsilon_j}f_i^{\otimes j}.
\]

We now combine these pointwise estimates, relabeling the
summands with \(a_i\ne0\) as \(i=1,\ldots,k\). For a density $u$ on $\R^m$ and $a\ne0$,
write $u^{[a]}(x)=|a|^{-m}u(x/a)$ for the density after scaling
by $a$. Set
\[
    w_j=v_{1,j}^{[a_1]}*\cdots*v_{k,j}^{[a_k]},
    \qquad C_j=(2e^{2j\varepsilon_j})^k=e^{o(j)}.
\]
Scaling preserves the pointwise inequalities. By monotonicity
of convolution,
\[
    w_j\leq C_j\,u_{1,j}^{[a_1]}*\cdots*u_{k,j}^{[a_k]}
         =C_jg_j.
\]
Indeed, $u_{i,j}^{[a_i]}$ is the density of $a_iU_{i,j}$,
and the summands are independent.

Likewise, scaling acts on each tensor block, so
$(f_i^{\otimes j})^{[a_i]}=(f_i^{[a_i]})^{\otimes j}$.
By Fubini's theorem,
\[
\begin{aligned}
    w_j
    &\leq C_j\,
       (f_1^{\otimes j})^{[a_1]}*\cdots*
       (f_k^{\otimes j})^{[a_k]}\\
    &=C_j\bigl(f_1^{[a_1]}*\cdots*f_k^{[a_k]}\bigr)^{\otimes j}
      =C_jg^{\otimes j}.
\end{aligned}
\]
Thus $w_j$ satisfies the required comparison with both densities.
Since $g_j$ and $g^{\otimes j}$ are log-concave, applying the
claim to each gives
\[
    h(g_j)=h(w_j)+o(j)
          =h(g^{\otimes j})+o(j)
          =jh(g)+o(j).
\]
Dividing by $j$ proves the limit.
\end{proof}

\begin{proof}[Proof of Theorem~\ref{thm:uniform-renyi-rogers-shephard}]
Set
\[
F(x)=
\left(\frac{|K\cap(K+x)|}{|K|}\right)^{1/N},
\qquad x\in K-K.
\]
By the Brunn--Minkowski inequality, $F$ is concave
and $F(0)=1$. Hence, for $0<s<t<1$,
\[
\frac{1-t}{1-s}\{F\geq s\}
\subseteq\{F\geq t\}.
\]
It follows that the function
\[
t\longmapsto
\frac{|\{F\geq t\}|}{(1-t)^N}
\]
is nondecreasing on $(0,1)$. Since $p>1$, Chebyshev's integral inequality and the
layer-cake representation give
\[
\begin{aligned}
\frac{\int_{K-K}F^{Np}(x)\,dx}
     {\int_{K-K}F^N(x)\,dx}
&=
p\frac{\int_0^1t^{Np-1}|\{F\geq t\}|\,dt}
       {\int_0^1t^{N-1}|\{F\geq t\}|\,dt}\\
&\geq
p\frac{\int_0^1t^{Np-1}(1-t)^N\,dt}
       {\int_0^1t^{N-1}(1-t)^N\,dt}\\
&=
\frac{\binom{2N}{N}}{\binom{(p+1)N}{N}}.
\end{aligned}
\]
On the other hand, the density of $U-U'$ is
\[
f_{U-U'}(x)=\frac{F^N(x)}{|K|},
\]
and therefore
\[
\int_{K-K}F^N(x)\,dx=|K|.
\]
Consequently,
\[
\begin{aligned}
h_p(U-U')-h_p(U)
&=
\frac{1}{1-p}
\log\frac{\int_{K-K}F^{Np}(x)\,dx}
          {\int_{K-K}F^N(x)\,dx}\\
&\leq
\frac{1}{p-1}
\log\frac{\binom{(p+1)N}{N}}{\binom{2N}{N}}.
\end{aligned}
\]

Finally, if $K$ is a simplex, then
\[
F(x)=1-\|x\|_{K-K},
\qquad x\in K-K,
\]
and hence
\[
|\{F\geq t\}|=(1-t)^N|K-K|.
\]
Thus equality holds throughout the proof.
\end{proof}

The uniform density and the difference density are bounded and
compactly supported, so their R\'enyi entropies converge to their
Shannon entropies as \(p\downarrow1\). Differentiating the logarithm
of the binomial coefficient at \(p=1\) gives
\(N\sum_{\ell=N+1}^{2N}1/\ell\leq N\log 2\).
By translation invariance, we may place a maximizer of the density
of \(X\) at the origin. The resulting uniform bound and
\eqref{eq:entropy-increment-reduction} give
Theorem~\ref{thm:shannon-rogers-shephard}.

\section{A digestion of the entropic proof of \cite{HanZhanZhouZhu} and its geometric connections}
\label{sec:entropic-digestion}

We present a digestion of the proof of the entropic Rogers--Shephard
inequality in \cite{HanZhanZhouZhu}.
We highlight the main ideas and explain their connection with the
classical geometric problem.

\begin{theorem}[Entropic Rogers--Shephard inequality]
\label{thm:entropic-rs}
Let $X$ have a log-concave probability density on $\mathbb R^d$,
and let $X'$ be an independent copy of $X$. Then
\begin{equation}\label{eq:entropic-rs-bound}
h_p(X-X')\leq h_p(X)+d\log2,
\qquad p\in[1,\infty].
\end{equation}
The constant $d\log2$ is sharp for every such $p$.
\end{theorem}

\begin{proof}
Let $f$ denote the density of $X$ and let $g$ denote the density
of $X-X'$. We first fix $1<p<\infty$. Since $1-p<0$, the definition
of R\'enyi entropy shows that \eqref{eq:entropic-rs-bound}
is equivalent to
\begin{equation}\label{eq:entropic-rs-power-bound}
\int_{\mathbb R^d}g(x)^p\,dx
\geq
2^{-d(p-1)}\int_{\mathbb R^d}f(x)^p\,dx.
\end{equation}

\noindent\textbf{Step 1: The overlap identity.}

In the geometric proof, the overlap is defined by the indicator functions of $K$. Replacing $\mathbf 1_K$ with $f$
gives
\[
g(x)=\int_{\mathbb R^d}f(y)f(y-x)\,dy,
\]
which is exactly the density of $X-X'$. Its integral is
$(\int f)^2=1$.

For the comparison at order $p$, we introduce the powered overlap
\[
F_p(x)=\int_{\mathbb R^d}
\bigl[f(y)f(y-x)\bigr]^{(p+1)/2}\,dy.
\]
Thus $F_1=g$. Tonelli's theorem and translation invariance give
\begin{equation}\label{eq:entropic-overlap-identity}
\begin{aligned}
\int_{\mathbb R^d}F_p(x)\,dx
&=
\int_{\mathbb R^d}f(y)^{(p+1)/2}
\left(\int_{\mathbb R^d}f(y-x)^{(p+1)/2}\,dx\right)\,dy\\
&=
\left(\int_{\mathbb R^d}f(y)^{(p+1)/2}\,dy\right)^2.
\end{aligned}
\end{equation}
Since $(p+1)/2$ is the midpoint of $1$ and $p$, the
normalized-moment comparison in Step~3 will relate this integral
to $\int f^p$.

\medskip
\noindent\textbf{Step 2: The chord comparison.}

The geometric proof uses the concavity of
\[
x\longmapsto |K\cap(x+K)|^{1/d}
\]
to draw chords along rays in $K-K$. In the entropic setting,
the overlap is the density $g$, and log-concavity makes the
logarithm the natural counterpart of the $1/d$-power.
For fixed $x$, we place $\log g(x)$, after normalization, on a
concave curve by varying the exponent and the translation in
the overlap integral. The chord of that curve gives the desired
lower bound.

For a fixed $x\in\mathbb R^d$, define
\[
G_x(t)=\int_{\mathbb R^d}
\left[
f\left(\frac{y+tx}{1+t}\right)
f\left(\frac{y-tx}{1+t}\right)
\right]^{(1+t)/2}\,dy,
\qquad t\geq0.
\]
We first show that $G_x$ is log-concave in $t$.
Recall the perspective property: if $\log f$ is concave, then
\[
(u,s)\longmapsto s\log f(u/s),
\qquad u\in\mathbb R^d,\quad s>0,
\]
is jointly concave, with the convention $\log0=-\infty$.
Since $x$ is fixed, the maps
\[
(y,t)\longmapsto(y+tx,1+t),
\qquad
(y,t)\longmapsto(y-tx,1+t)
\]
are affine. Consequently,
\[
\frac{1+t}{2}
\left[
\log f\left(\frac{y+tx}{1+t}\right)
+
\log f\left(\frac{y-tx}{1+t}\right)
\right]
\]
is concave in $(y,t)$: each summand is one half of the
perspective composed with an affine map. This expression is
the logarithm of the integrand defining $G_x$.
The integrand is therefore jointly log-concave in $(y,t)$,
and Pr\'ekopa's theorem implies that $G_x$ is log-concave in $t$.

We next compute the three values that enter the chord comparison.
At $t=0$, the two arguments of $f$ coincide, so $G_x(0)=\int f=1$.
For the other values, the substitution $u=\frac{y+tx}{1+t}$ gives
\[
G_x(0)=1,\qquad
G_x(1)=2^d g(x),\qquad
G_x(p)=(p+1)^d
F_p\left(\frac{2p}{p+1}x\right).
\]
The value at $t=1$ gives the density to be bounded, and the
value at $t=p$ gives the powered overlap from Step~1.

Suppose first that $G_x(p)>0$. Since
\[
1=\left(1-\frac1p\right)0+\frac1p\,p,
\]
concavity of $\log G_x$ gives
\[
\log G_x(1)
\geq
\left(1-\frac1p\right)\log G_x(0)
+\frac1p\log G_x(p)
=
\frac1p\log G_x(p).
\]
This is the height at $t=1$ of the chord between
$(0,0)$ and $(p,\log G_x(p))$.
Exponentiating and substituting the endpoint values, we obtain
\begin{equation}\label{eq:entropic-pointwise-chord}
g(x)^p
\geq
\frac{(p+1)^d}{2^{dp}}\,
F_p\left(\frac{2p}{p+1}x\right).
\end{equation}
When $G_x(p)=0$, the right-hand side is zero, so this inequality
also holds in that case.

\begin{figure}[H]
\centering
\begin{tikzpicture}[x=1.65cm,y=1.25cm,>=stealth]
  \draw[->] (-.1,0) -- (3.55,0) node[right] {$t$};
  \draw[->] (0,-.06) -- (0,2.8);

  \draw[black,thick,domain=0:3,samples=60,variable=\tt]
    plot ({\tt},{1.2*(\tt)-.15*(\tt)*(\tt)});
  \draw[blue!70!black,thick] (0,0) -- (3,2.25);

  \draw[densely dashed,gray] (1,0) -- (1,1.05);
  \draw[densely dashed,gray] (3,0) -- (3,2.25);

  \fill (0,0) circle (1.3pt);
  \fill (1,1.05) circle (1.6pt);
  \fill (3,2.25) circle (1.4pt);
  \fill[blue!70!black] (1,.75) circle (1.6pt);

  \node[below] at (0,0) {$0$};
  \node[below] at (1,0) {$1$};
  \node[below] at (3,0) {$p$};
  \node[left] at (-.03,.2) {$\log G_x(0)=0$};
  \node[above] at (1.9,2.1) {$\log G_x(t)$};
  \node[right] at (3.04,2.25) {$\log G_x(p)$};

  \draw (1,1.05) -- (.9,1.65)
    node[above] {$\log G_x(1)$};
  \draw[blue!70!black] (1,.75) -- (1.55,.55)
    node[right] {$\dfrac1p\log G_x(p)$};
\end{tikzpicture}
\caption{A schematic chord comparison for a fixed $x$ with
$G_x(p)>0$. The black curve is $\log G_x$. The blue chord joins
its values at $t=0$ and $t=p$. At $t=1$, the black point lies
above the blue point.}
\label{fig:entropic-chord-comparison}
\end{figure}
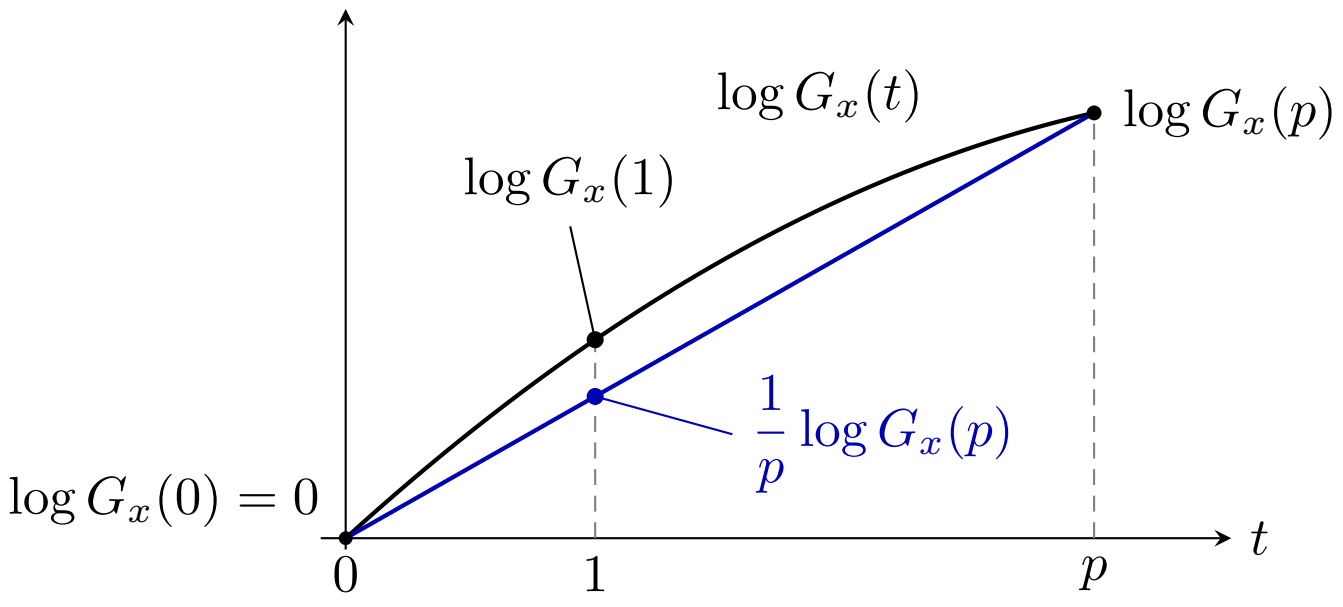

\noindent\textbf{Step 3: Integration and comparison of moments.}

We now integrate the pointwise comparison
\eqref{eq:entropic-pointwise-chord}. A change of variables yields
\begin{align*}
\int_{\mathbb R^d}g(x)^p\,dx
&\geq
\frac{(p+1)^d}{2^{dp}}
\int_{\mathbb R^d}
F_p\left(\frac{2p}{p+1}x\right)\,dx\\
&=
\frac{(p+1)^{2d}}{2^{d(p+1)}p^d}
\int_{\mathbb R^d}F_p(x)\,dx\\
&=
\frac{(p+1)^{2d}}{2^{d(p+1)}p^d}
\left(\int_{\mathbb R^d}f^{(p+1)/2}\right)^2.
\end{align*}
In the last equality we used the overlap identity from Step~1.
It remains to compare this squared integral with $\int f^p$.

By Theorem~\ref{thm:normalized-moments}, the function
\[
s\longmapsto s^d\int_{\mathbb R^d}f^s
\]
is log-concave on $(0,\infty)$. Applying log-concavity at the
midpoint $(p+1)/2$ of $1$ and $p$, and using $\int f=1$, gives
\[
\left[
\left(\frac{p+1}{2}\right)^d
\int_{\mathbb R^d}f^{(p+1)/2}
\right]^2
\geq
\left(1^d\int_{\mathbb R^d}f\right)
\left(p^d\int_{\mathbb R^d}f^p\right)
=
p^d\int_{\mathbb R^d}f^p.
\]
Equivalently,
\[
\left(\int_{\mathbb R^d}f^{(p+1)/2}\right)^2
\geq
\frac{4^d p^d}{(p+1)^{2d}}
\int_{\mathbb R^d}f^p.
\]
Substituting this bound into the integrated chord comparison
and cancelling the intermediate constants gives
\begin{align*}
\int_{\mathbb R^d}g^p
&\geq
\frac{(p+1)^{2d}}{2^{d(p+1)}p^d}
\frac{4^d p^d}{(p+1)^{2d}}
\int_{\mathbb R^d}f^p\\
&=
2^{-d(p-1)}\int_{\mathbb R^d}f^p.
\end{align*}
This is \eqref{eq:entropic-rs-power-bound}.
Taking logarithms and dividing by $1-p<0$ yields
\eqref{eq:entropic-rs-bound} for every $p>1$.

To obtain the Shannon case, we let $p\downarrow1$.
The densities $f$ and $g$ are log-concave, hence bounded, and
all their positive powers are integrable. These properties justify
differentiation under the integral at order $1$, giving
\[
\lim_{p\downarrow1}h_p(X)
=
-\int_{\mathbb R^d}f\log f=h(X),
\qquad
\lim_{p\downarrow1}h_p(X-X')
=
-\int_{\mathbb R^d}g\log g=h(X-X').
\]
Passing to the limit proves
\[
h(X-X')\leq h(X)+d\log2.
\]

For $p=\infty$, taking $p$-th roots of the power-integral inequality
gives
\[
\|g\|_p\geq 2^{-d(1-1/p)}\|f\|_p.
\]
Since $f,g\in L^1\cap L^\infty$, their $L^p$ norms converge to
their $L^\infty$ norms as $p\to\infty$. Hence
\[
\|g\|_\infty\geq 2^{-d}\|f\|_\infty.
\]
Taking negative logarithms gives
\[
h_\infty(X-X')\leq h_\infty(X)+d\log2.
\]

Finally, sharpness follows by taking $X$ with independent
standard exponential coordinates. In this case
\[
f(x)=e^{-\sum_{j=1}^d x_j}\mathbf 1_{[0,\infty)^d}(x),
\qquad
g(x)=2^{-d}e^{-\sum_{j=1}^d|x_j|},
\]
and direct integration gives
\[
\int_{\mathbb R^d}f^p=p^{-d},
\qquad
\int_{\mathbb R^d}g^p
=
2^{-d(p-1)}p^{-d}.
\]
Thus equality holds for every $p>1$, and passage to the limits
also gives equality at $p=1$ and $p=\infty$.
\end{proof}

\section{Proofs for linear images and weighted differences}
\label{sec:generalized-proofs}

\subsection{The entropic lemma}

We begin by describing the change of variables obtained by solving
$Ax=y$ for the first $r$ coordinates of $x$. This is exactly what we will need when trying to compute the density of $\mathcal{A}(X)$. Since $A$ has rank $r$,
it has $r$ linearly independent columns. By relabelling the input
coordinates, we may assume that these columns come first. They form
an invertible matrix $A_1$, and the remaining $s=m-r$ columns form $A_2$.

Writing $x=(u,w)\in\R^r\times\R^{m-r}$, the equation $Ax=y$
becomes $A_1u+A_2w=y$. Solving for $u$ gives
$u=A_1^{-1}y-A_1^{-1}A_2w$, and hence
\[
    x
    =
    \begin{pmatrix}u\\ w\end{pmatrix}
    =
    \underbrace{\begin{pmatrix}A_1^{-1}\\ 0\end{pmatrix}}_{R}\,y
    +
    \underbrace{\begin{pmatrix}-A_1^{-1}A_2\\ I_{m-r}\end{pmatrix}}_{B}\,w.
\]
We apply this change of variables blockwise when the input
coordinates belong to $\R^d$. The matrix of the scalar change
of variables $(y,w)\mapsto Ry+Bw$ is
\[
    [R\mid B]
    =
    \begin{pmatrix}
        A_1^{-1} & -A_1^{-1}A_2\\
        0 & I_{m-r}
    \end{pmatrix}.
\]
This matrix is block upper triangular, so its absolute
determinant is $|{\det A_1^{-1}}|=D^{-1}$, where $D=|\det A_1|$.
The same scalar matrix acts separately on each of the $d$
coordinates, giving absolute Jacobian determinant $D^{-d}$.

\begin{lemma}\label{lem:linear-image-density}
With the notation above, $\cA(X)$ has a log-concave density $g$
given by
\begin{equation}\label{eq:linear-image-density}
    g(y)
    =
    D^{-d}\int_{(\R^d)^s}
    \prod_{i=1}^m f\bigl((Ry+Bw)_i\bigr)\,dw.
\end{equation}
\end{lemma}

\begin{proof}
Write $x=(u,w)$, where $u$ consists of the first $r$ blocks
and $w$ of the remaining $s$ blocks. Consider the invertible
transformation
\[
    T(u,w)=(A_1u+A_2w,w).
\]
Its inverse is
\[
    T^{-1}(y,w)
    =
    \bigl(A_1^{-1}(y-A_2w),w\bigr)
    =
    Ry+Bw.
\]
The scalar matrix of $T$ is block upper triangular, with
diagonal blocks $A_1$ and $I_s$. Since it acts on each of
the $d$ coordinates, its absolute determinant is $D^d$.

Set $W=(X_{r+1},\ldots,X_m)$. Then
$T(X_1,\ldots,X_m)=(\cA(X),W)$. Taking the marginal of this
joint density and applying the change-of-variables formula gives
\begin{align*}
    g(y)
    &=
    \int_{(\R^d)^s} f_{(\cA(X),W)}(y,w)\,dw\\
    &=
    \int_{(\R^d)^s} f_{T(X_1,\ldots,X_m)}(y,w)\,dw\\
    &=
    \frac{1}{|\det T|}
    \int_{(\R^d)^s}
    f_{(X_1,\ldots,X_m)}\bigl(T^{-1}(y,w)\bigr)\,dw\\
    &=
    D^{-d}\int_{(\R^d)^s}
    \prod_{i=1}^m f\bigl((Ry+Bw)_i\bigr)\,dw,
\end{align*}
where the last equality uses the independence of the copies.
This proves \eqref{eq:linear-image-density}. Each argument
$(Ry+Bw)_i$ is linear in $(y,w)$, so the integrand is jointly
log-concave. Pr\'ekopa's theorem therefore implies that $g$
is log-concave.
\end{proof}

\begin{lemma}\label{lem:main}
Let $\lambda_1,\dots,\lambda_m\in(0,1]$ satisfy $\sum_i\lambda_i=s$,
and let $z_1,\dots,z_m\in\R^d$. Then for every $p\in[1,\infty]$,
\begin{equation}\label{eq:main}
    h_p(\cA(X))-r\,h_p(X)
    \leq
    d\log D-
    \log\int_{(\R^d)^s}
    \prod_{i=1}^m
    f\left(\frac{z_i+(Bw)_i}{\lambda_i}\right)^{\lambda_i}
    \,dw.
\end{equation}
\end{lemma}

\begin{proof}[Proof of Lemma~\ref{lem:main}]
Let $g$ denote the density of $\cA(X)$, write
$z=(z_1,\ldots,z_m)$, and set
\[
    M=
    \int_{(\R^d)^s}
    \prod_{i=1}^m
    f\left(\frac{z_i+(Bw)_i}{\lambda_i}\right)^{\lambda_i}
    \,dw.
\]
We may assume $M>0$, since the entropy bound is immediate
when $M=0$. Fix $1<p<\infty$. Since $1-p<0$, the inequality
\eqref{eq:main} is equivalent to
\begin{equation}\label{eq:linear-image-power-bound}
    \int_{(\R^d)^r}g^p
    \geq
    \left(\frac{M}{D^d}\right)^{p-1}
    \left(\int_{\R^d}f^p\right)^r.
\end{equation}

\medskip
\noindent\textbf{Step 1. The overlap identity.}\par\nobreak

Lemma~\ref{lem:linear-image-density} gives the overlap formula
for $g$.

In the two-copy proof, the powered overlap is obtained by
raising both density factors to $(p+1)/2$, where $(p+1)/2$ is the midpoint of $p$ and $1$. Here we assign
one exponent to each of the $m$ factors. For $t\geq0$, set
$q_i(t)=\lambda_i+(1-\lambda_i)t$, so that
$q_i(0)=\lambda_i$ and $q_i(1)=1$. The choice here is again made so at $p$, $q_i(p)$ is between $1,p$. Define
\[
    F_p(y)
    =
    D^{-d}\int_{(\R^d)^s}
    \prod_{i=1}^m f\bigl((Ry+Bw)_i\bigr)^{q_i(p)}\,dw.
\]
At order $1$, this recovers $F_1=g$. In the two-copy case
$A=(1,-1)$ with $\lambda_1=\lambda_2=1/2$, we have $D=1$,
$Ry+Bw=(y+w,w)$, and $q_1(p)=q_2(p)=(p+1)/2$. Hence
\[
    F_p(y)
    =
    \int_{\R^d}[f(y+w)f(w)]^{(p+1)/2}\,dw
    =
    \int_{\R^d}[f(v)f(v-y)]^{(p+1)/2}\,dv,
\]
which is the powered overlap used for $X-X'$.

To integrate $F_p$, use $u=Ry+Bw$. The Jacobian cancels
the factor $D^{-d}$, and Tonelli's theorem gives
\begin{equation}\label{eq:linear-image-overlap}
\begin{aligned}
    \int_{(\R^d)^r}F_p(y)\,dy
    &=
    \int_{(\R^d)^m}\prod_{i=1}^m f(u_i)^{q_i(p)}
    \,du_1\cdots du_m\\
    &=
    \prod_{i=1}^m\left(\int_{\R^d}f^{q_i(p)}\right).
\end{aligned}
\end{equation}
This product of $m$ moments extends the squared-moment
identity in the two-copy proof.

\medskip
\noindent\textbf{Step 2. The chord comparison.}\par\nobreak

In the two-copy proof, the shift in the numerators varies
linearly in $t$, and both factors use the perspective scale
$(1+t)/2$. Here the exponent $q_i(t)$ serves as the
perspective scale for the $i$th factor. For fixed $y\in(\R^d)^r$, define
\[
    G_y(t)
    =
    \frac{1}{M}
    \int_{(\R^d)^s}\prod_{i=1}^m
    f\left(
        \frac{z_i+t(Ry)_i+(Bw)_i}{q_i(t)}
    \right)^{q_i(t)}
    \,dw,
    \qquad t\geq0.
\]
The factor $t$ in front of $Ry$ makes all these curves start
from the same fiber at $t=0$. The factor $M^{-1}$ normalizes
their common initial value. Exponential decay of $f$ and
injectivity of $B$ give finiteness of the fiber integrals.

For $A=(1,-1)$, $z=0$, and $\lambda_1=\lambda_2=1/2$, we have
$tRy+Bw=(ty+w,w)$, $q_1(t)=q_2(t)=(1+t)/2$, and
$M=\int_{\R^d}f(2w)\,dw=2^{-d}$. Thus
\begin{align*}
    G_y(t)
    &=
    2^d\int_{\R^d}
    \left[
        f\left(\frac{2(w+ty)}{1+t}\right)
        f\left(\frac{2w}{1+t}\right)
    \right]^{(1+t)/2}\,dw\\
    &=
    \int_{\R^d}
    \left[
        f\left(\frac{v+ty}{1+t}\right)
        f\left(\frac{v-ty}{1+t}\right)
    \right]^{(1+t)/2}\,dv,
\end{align*}
where we used $v=2w+ty$. This is precisely the interpolation
used in the proof for $X-X'$.

To see that $G_y$ is log-concave, recall that the perspective
$(u,q)\mapsto q\log f(u/q)$ is jointly concave for $q>0$.
For each $i$, the map
\[
    (t,w)\longmapsto
    \bigl(z_i+t(Ry)_i+(Bw)_i,\ q_i(t)\bigr)
\]
is affine, and $q_i(t)>0$. Summing the resulting concave
functions over $i$ gives joint log-concavity of the integrand
in $(t,w)$. Pr\'ekopa's theorem therefore implies that $G_y$
is log-concave.

At $t=0$, $G_y(0)=1$ by construction.
At $t=1$, all the exponents and perspective scales equal one.
From \eqref{eq:linear-image-density}
\[
G_y(1)=\frac{1}{M}\int_{(\R^d)^s}
\prod_{i=1}^m f\bigl(z_i+(Ry)_i+(Bw)_i\bigr)\,dw
=\frac{D^d}{M}g(y+Az).
\]
Indeed, $RA=\begin{pmatrix}
    I_r& A_1^{-1}A_2\\ 0&0. 
\end{pmatrix}$ and thus $RAz=z-B\cdot(z_{r+1},\ldots,z_m)$. Thus, $Ry+RAz+Bw=Ry+z-B\cdot(w+(z_{r+1},\ldots,z_m))$ and the result follows from a change of variables.

At $t=p$, the interpolation gives
\[
    G_y(p)
    =
    \frac1M\int_{(\R^d)^s}
    \prod_{i=1}^m
    f\left(
        \frac{z_i+p(Ry)_i+(Bw)_i}{q_i(p)}
    \right)^{q_i(p)}
    \,dw.
\]
The factors $q_i(p)$ in the arguments of $f$ will produce
the normalized moments upon integration in $y$.

If $G_y(p)>0$, then, since
$1=(1-1/p)\cdot0+(1/p)\cdot p$, concavity of $\log G_y$ gives
\[
    \log G_y(1)
    \geq
    \left(1-\frac1p\right)\log G_y(0)+\frac1p\log G_y(p)
    =
    \frac1p\log G_y(p).
\]
The right-hand side is the height at $t=1$ of the chord joining
$(0,0)$ and $(p,\log G_y(p))$. Exponentiating and using the
formula for $G_y(1)$ yields
\begin{equation}\label{eq:linear-image-pointwise-chord}
    \left(\frac{D^d}{M}\right)^p g(y+Az)^p
    \geq G_y(p).
\end{equation}
This inequality also holds when $G_y(p)=0$.

\begin{figure}[H]
\centering
\begin{tikzpicture}[x=1.65cm,y=1.25cm,>=stealth]
  \draw[->] (-.1,0) -- (3.55,0) node[right] {$t$};
  \draw[->] (0,-.06) -- (0,2.8);

  \draw[black,thick,domain=0:3,samples=60,variable=\xx]
    plot ({\xx},{1.2*(\xx)-.15*(\xx)*(\xx)});
  \draw[blue!70!black,thick] (0,0) -- (3,2.25);

  \draw[densely dashed,gray] (1,0) -- (1,1.05);
  \draw[densely dashed,gray] (3,0) -- (3,2.25);

  \fill (0,0) circle (1.3pt);
  \fill (1,1.05) circle (1.6pt);
  \fill (3,2.25) circle (1.4pt);
  \fill[blue!70!black] (1,.75) circle (1.6pt);

  \node[below] at (0,0) {$0$};
  \node[below] at (1,0) {$1$};
  \node[below] at (3,0) {$p$};
  \node[left] at (-.03,.18) {$\log G_y(0)=0$};
  \node[above] at (1.95,2.1) {$\log G_y(t)$};
  \node[right] at (3.04,2.25) {$\log G_y(p)$};

  \draw (1,1.05) -- (.9,1.6)
    node[above] {$\log G_y(1)$};
  \draw[blue!70!black] (1,.75) -- (1.55,.55)
    node[right] {$\dfrac{1}{p}\log G_y(p)$};
\end{tikzpicture}
\caption{A schematic chord comparison for a fixed $y$ with
$G_y(p)>0$. The blue dot gives the chord height at $t=1$,
and the black dot gives $\log G_y(1)$.}
\label{fig:linear-image-chord}
\end{figure}
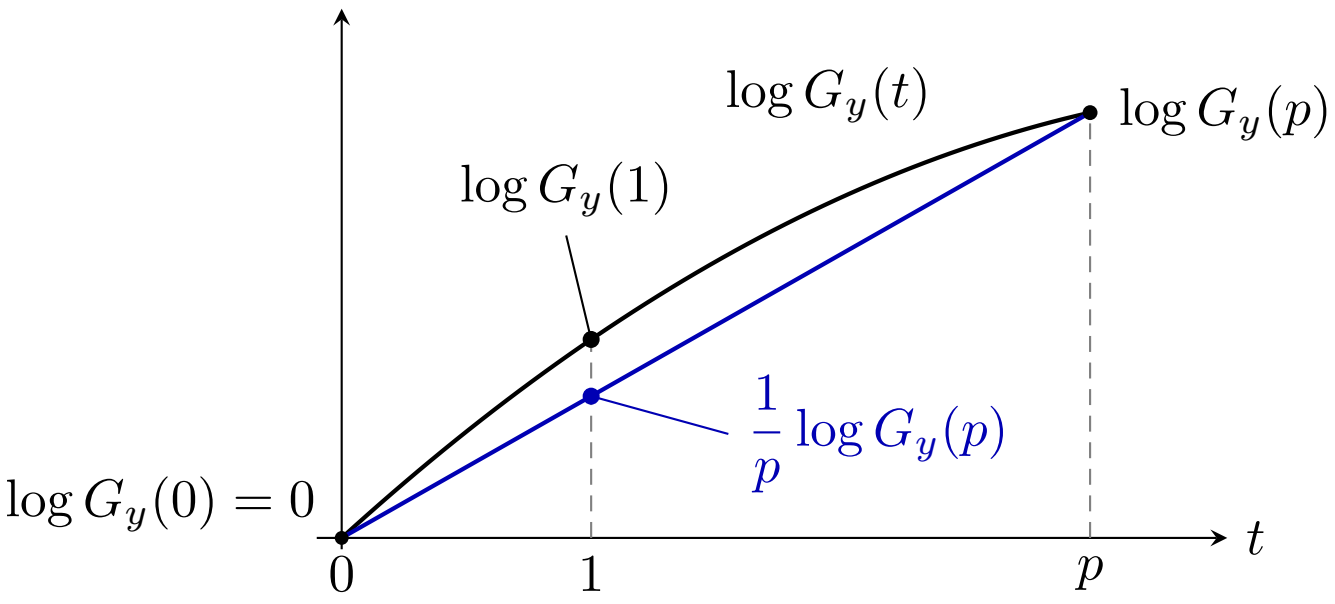

\medskip
\noindent\textbf{Step 3. Integration and comparison of moments.}\par\nobreak

By integrating \eqref{eq:linear-image-pointwise-chord} and
using translation invariance on the left, we obtain
\[
    \int_{(\R^d)^r}g^p
    \geq
    \left(\frac{M}{D^d}\right)^p
    \int_{(\R^d)^r}G_y(p)\,dy.
\]
To evaluate the integral on the right, substitute
$u=z+pRy+Bw$ in the joint $(y,w)$ integral. The dilation
$y\mapsto py$ contributes $p^{rd}$ to the Jacobian, while
the fiber change of variables contributes $D^{-d}$. The
translation by $z$ leaves the Jacobian unchanged. Thus
$dy\,dw=D^d p^{-rd}\,du$, and we obtain
\begin{align*}
    \int_{(\R^d)^r}G_y(p)\,dy
    &=
    \frac{D^d}{Mp^{rd}}
    \int_{(\R^d)^m}
    \prod_{i=1}^m f\left(\frac{u_i}{q_i(p)}\right)^{q_i(p)}
    \,du_1\cdots du_m\\
    &=
    \frac{D^d}{Mp^{rd}}
    \left(\prod_{i=1}^m q_i(p)^d\right)
    \int_{(\R^d)^r}F_p(y)\,dy\\
    &=
    \frac{D^d}{Mp^{rd}}
    \prod_{i=1}^m
    \left[
        q_i(p)^d\int_{\R^d}f^{q_i(p)}
    \right],
\end{align*}
where the second line uses a dilation in each $u_i$ block
and the overlap identity \eqref{eq:linear-image-overlap}.
Consequently,
\begin{equation}\label{eq:step}
    \int_{(\R^d)^r}g^p
    \geq
    \left(\frac{M}{D^d}\right)^{p-1}
    \frac1{p^{rd}}
    \prod_{i=1}^m
    \left[
        q_i(p)^d\int_{\R^d}f^{q_i(p)}
    \right].
\end{equation}

It remains to compare this product with $(\int f^p)^r$.
By Theorem~\ref{thm:normalized-moments}, the function
$q\mapsto q^d\int_{\R^d}f^q$ is log-concave. Since
$q_i(p)=\lambda_i\cdot1+(1-\lambda_i)p$ and $\int f=1$,
we obtain
\[
    q_i(p)^d\int_{\R^d}f^{q_i(p)}
    \geq
    \left(p^d\int_{\R^d}f^p\right)^{1-\lambda_i}.
\]
Multiplying and using $\sum_{i=1}^m(1-\lambda_i)=m-s=r$
gives
\[
    \prod_{i=1}^m
    \left[
        q_i(p)^d\int_{\R^d}f^{q_i(p)}
    \right]
    \geq
    p^{rd}\left(\int_{\R^d}f^p\right)^r.
\]
Substituting in \eqref{eq:step} cancels the factor $p^{-rd}$
and proves \eqref{eq:linear-image-power-bound}. Taking logarithms
and dividing by $1-p<0$ gives \eqref{eq:main}.

Boundedness and exponential decay of the log-concave densities
$f$ and $g$ justify the Shannon limit $p\downarrow1$.
For $p=\infty$, take $p$-th roots in
\eqref{eq:linear-image-power-bound} and let $p\to\infty$ to get
\[
    \|g\|_\infty
    \geq
    \frac{M}{D^d}\|f\|_\infty^r.
\]
Taking negative logarithms gives \eqref{eq:main} at $p=\infty$.
\end{proof}
\subsection{The sharp bound for a one-dimensional kernel}

\begin{proof}[Proof of Theorem~\ref{thm:sharp}]
When $m=r+1$, we write $x=(u,w)\in\R^r\times\R$. Thus $B=v$,
where $v$ generates $\ker A$ and has last coordinate $1$. Indeed,
if $Ax=0$, then $A_1u+A_2w=0$, so $u=-A_1^{-1}A_2w$. Every
point in the kernel is therefore of the form
$x=(-A_1^{-1}A_2w,w)=Bw$ for some $w\in\R$. Let
$\Delta_j=(-1)^{j+1}\det A_{\widehat j}$ be the signed maximal
minors. Cramer's rule gives $v=(-1)^r\Delta/\det A_1$. The
kernel hypothesis implies $v\geq0$, and
\[
D\|v\|_1=\sum_{j=1}^{r+1}|\det A_{\widehat j}|.
\]
When all $v_i>0$, choose $\lambda_i=v_i/\|v\|_1$ and $z_i=0$
in Lemma~\ref{lem:main}. Then
\[
\int_{\R^d}\prod_{i=1}^mf\Bigl(\frac{v_iw}{\lambda_i}\Bigr)^{\lambda_i}dw=\int_{\R^d}f(\|v\|_1w)\,dw=\|v\|_1^{-d},
\]
so \eqref{eq:main} gives $h_p(\cA(X))-r\,h_p(X)\le d\log(D\|v\|_1)$.
If some $v_i=0$, take $\lambda_i=\varepsilon$ and
$z_i=\varepsilon x_*$ for these indices, where $f(x_*)>0$.
Multiply the remaining $\lambda_i$ by
$1-\varepsilon\,\#\{i:v_i=0\}$ and let $\varepsilon\to0$.

To verify equality, take $X=\mathcal E$, where $\mathcal E$
has independent standard exponential coordinates. Its density is
\[
    f_{\mathcal E}(x)
    =
    \exp\left(-\sum_{k=1}^d x_k\right)
    \mathbf 1_{\R_+^d}(x).
\]
Since $f_{\mathcal E}(x)^p=f_{\mathcal E}(px)$, we have
$\int_{\R^d}f_{\mathcal E}^p=p^{-d}$. Let $g$ denote the density of $\cA(\mathcal E)$. For
$1\leq k\leq d$, set
\[
    M_k(y)
    =
    \max_{\{i:v_i>0\}}
    \left\{-\frac{(Ry)_{i,k}}{v_i}\right\},
\]
and let $C=\{y:(Ry)_i\in\R_+^d\text{ for every }i
\text{ with }v_i=0\}$. In the density formula
\eqref{eq:linear-image-density}, the conditions
$(Ry)_i+v_iw\in\R_+^d$ amount to $y\in C$ and
$w_k\geq M_k(y)$ for every $k$. Consequently,
\begin{align*}
    g(y)
    &=
    \frac{\mathbf 1_C(y)}{D^d}
    \exp\left(-\sum_{i=1}^{r+1}\sum_{k=1}^d(Ry)_{i,k}\right)
    \prod_{k=1}^d
    \int_{M_k(y)}^\infty e^{-\|v\|_1 t}\,dt\\
    &=
    \frac{\mathbf 1_C(y)}{(D\|v\|_1)^d}
    \exp\left(
        -\sum_{i=1}^{r+1}\sum_{k=1}^d(Ry)_{i,k}
        -\|v\|_1\sum_{k=1}^d M_k(y)
    \right).
\end{align*}
Each $M_k$ is positively homogeneous of degree one, and $C$
is a cone. Hence
\[
    g(y)^p=(D\|v\|_1)^{d(1-p)}g(py).
\]
Integrating and using $\int g=1$, we obtain
\begin{align*}
    \int_{(\R^d)^r}g(y)^p\,dy
    &=
    (D\|v\|_1)^{d(1-p)}p^{-rd}\\
    &=
    (D\|v\|_1)^{d(1-p)}
    \left(\int_{\R^d}f_{\mathcal E}^p\right)^r.
\end{align*}
Taking logarithms and dividing by $1-p$ gives
\[
    h_p(\cA(\mathcal E))-r\,h_p(\mathcal E)
    =
    d\log(D\|v\|_1)
    =
    d\log\left(\sum_{j=1}^{r+1}|\det A_{\widehat j}|\right).
\]
The endpoint orders follow by continuity, as in
Lemma~\ref{lem:main}.
\end{proof}

\subsection{The entropy comparisons from log-Brunn--Minkowski}

\begin{proof}[Proof of Lemma~\ref{lem:multi}]
Let $K_i(u)=\{V_i\le u\}$ and set
\[
C(t,u)=\bigcap_i\{x:L_ix\in e^{-t_i}K_i(u_i)\}.
\]
Convexity of the $V_i$, the arithmetic--geometric mean inequality,
and the definition of the logarithmic sum give
\[
(1-\theta)\cdot C(t,u)+_0\theta\cdot C(t',u')\subset C\bigl((1-\theta)t+\theta t',(1-\theta)u+\theta u'\bigr).
\]
Log-Brunn--Minkowski inequality gives log-concavity of
$|C(t,u)|$ in $(t,u)$. Notice that at positive levels, evenness gives origin symmetry, finiteness of the potentials near \(0\) gives nonempty interior, and lower semicontinuity together with finite volume gives compactness.

By the layer-cake representation, the
integral in the lemma equals
\[
\int_{\R_+^m}e^{-\sum_iu_i}|C(t,u)|\,du.
\]
Pr\'ekopa's theorem gives the conclusion.
\end{proof}
The identity below is the higher-order counterpart of
\(h_\infty(X-Y)=h_2(X)\).

\begin{lemma}
\label{lem:higher-order-min-entropy}
Let \(X\) have density \(f\in L^{r+1}(\R^n)\). Then
\begin{equation}
h_\infty\bigl(\cD^r(X)\bigr)
=
r h_{r+1}(X).
\label{eq:higher-order-min-entropy}
\end{equation}
\end{lemma}
The proof is an application of H\"older's inequality.

\begin{proof}[Proof of Theorem~\ref{thm:B}]
For $p=\infty$, the even log-concave density $g_t$ of $Y_t$
attains its maximum at zero, so $h_\infty(Y_t)=-\log g_t(0)$.
Let $T(x_1,\dots,x_m)=\sum_i T_ix_i$ and let $f_i$ denote
the density of $X_i$. Integrating over the fibers of $T$ gives
\[
g_t(0)=c\,e^{-\sum_id_it_i}\int_{\ker T}\prod_if_i(e^{-t_i}x_i)\,dx,
\]
where $c$ is independent of $t$. This expression is log-concave
in $t$ by Lemma~\ref{lem:multi}.

For integer $p\geq2$, Lemma~\ref{lem:higher-order-min-entropy} gives
\[
h_p(Y_t)=\frac{1}{p-1}h_\infty(\cD^{p-1}(Y_t)).
\]
Using the decomposition
\[
\cD^{p-1}(Y_t)=\sum_ie^{t_i}(I_{p-1}\otimes T_i)\cD^{p-1}(X_i),
\]
we may apply the $p=\infty$ case to the independent, log-concave,
symmetric vectors $\cD^{p-1}(X_i)$. When $p=2$, the difference
$X_i-X'_i$ is symmetric for every $X_i$.
\end{proof}

\begin{proof}[Proof of Corollary~\ref{cor:B}]
For part (a), Theorem~\ref{thm:B} gives the convexity of
$t\mapsto h_p(\cD^r_{e^t}(X))$. Apply this to
$\log(a^{1-\theta}b^{\theta})=(1-\theta)\log a+\theta\log b$.

For part (b), the functions
$t\mapsto h_p(\cD^r_{e^t}(X))$ and $t\mapsto h_p(\sum_ie^{t_i}X_i)$
are convex and invariant under permutations of $t$, hence
Schur-convex. The vector $\log a$ majorizes the constant
vector with entries equal to the mean of its coordinates.
Schur-convexity and the affine transformation rule
\eqref{eq:affine-entropy} give the two bounds.
\end{proof}

\begin{proof}[Proof of Proposition~\ref{prop:approx}]
Let $g_t$ be the density of $Y_t$. The function
$F(q)=\log\int g_t^q$ is convex by H\"older's inequality, and
$n\log q+F(q)$ is concave by Theorem~\ref{thm:normalized-moments}.
Thus $F(p)$ lies below the linear interpolation of $F(k)$ and
$F(k+1)$ by at most $n\log\frac{p}{k^{1-\alpha}(k+1)^\alpha}$.
At the integer orders these log-moments are concave in $t$ by
Theorem~\ref{thm:B}, with $F(1)=0$. Applying the resulting
comparison at $t$, $t'$, and $(1-\theta)t+\theta t'$ gives
the stated R\'enyi bound. Letting $p\downarrow1$ gives the
Shannon bound.
\end{proof}

\section{Proof of the discrete entropy inequality}\label{sec:discrete-proofs}

\begin{proof}[Proof of Theorem~\ref{thm:discrete-rogers-shephard}]
Let \(f\) and \(g\) denote the probability mass functions of
\(X\) and \(X-X'\), respectively.
For $1<p<\infty$, the desired inequality is equivalent to
\begin{equation}\label{eq:discrete-RS-power-bound}
\sum_{k\in\Z}g(k)^p
\geq
2^{1-p}\sum_{j\in\Z}f(j)^p.
\end{equation}

We begin with the sum on the left. Write
\[
f_1^\downarrow\geq f_2^\downarrow\geq\cdots,
\qquad
g_1^\downarrow\geq g_2^\downarrow\geq\cdots
\]
for the masses arranged in nonincreasing order, padding with
zeros when necessary. Rearrangement changes their order but
preserves their values, so
\[
\sum_{k\in\Z}g(k)^p
=
\sum_{i\geq1}(g_i^\downarrow)^p.
\]

To obtain the factor $2^{1-p}$, we split each mass of $f$
into two equal parts. This gives the decreasing probability
sequence $b$ defined by
\[
b_{2i-1}=b_{2i}=\frac12f_i^\downarrow,
\qquad i\geq1.
\]
Indeed,
\[
\sum_{i\geq1}b_i^p
=
2\sum_{i\geq1}
\left(\frac{f_i^\downarrow}{2}\right)^p
=
2^{1-p}\sum_{j\in\Z}f(j)^p.
\]
Thus our task is to compare the power sum of $g^\downarrow$
with that of $b$. Since $t\mapsto t^p$ is convex for $p>1$,
Karamata's inequality (Theorem~\ref{thm:discrete-karamata})
shows that it suffices to prove
\[
g\succ b.
\]
This majorization also proves the endpoint inequalities. For
Shannon entropy, apply Karamata's inequality to \(t\log t\)
and use \(H(b)=H(X)+\log 2\). For min-entropy, the first
partial sum gives \(g_1^\downarrow\geq b_1=f_1^\downarrow/2\).

Independence gives the discrete overlap formula
\[
g(k)=\sum_{j\in\Z}f(j)f(j-k),
\qquad k\in\Z.
\]
For the comparison below, we organize the products $f(j)f(\ell)$
according to their sum $s=j+\ell$. For any finite set
$A\subset\Z$, Tonelli's theorem gives
\begin{equation}\label{eq:discrete-slice-identity}
\begin{aligned}
\sum_{s\in\Z}\sum_{j\in A}f(j)f(s-j)
&=
\sum_{j\in A}f(j)\sum_{s\in\Z}f(s-j)\\
&=
\sum_{j\in A}f(j).
\end{aligned}
\end{equation}
Thus summing over all fixed-sum slices recovers the probability
assigned to $A$ by the original distribution.

Define the cumulative mass curves at nonnegative integers by
\[
L_g(m)=\sum_{i=1}^{m}g_i^\downarrow,
\qquad
L_b(m)=\sum_{i=1}^{m}b_i,
\qquad
L_g(0)=L_b(0)=0,
\]
and extend them linearly between consecutive integers. Their
slopes are the corresponding decreasing masses, so both
curves are concave. Since $b_{2i-1}=b_{2i}$, $L_b$ is affine
on every interval $[2m,2m+2]$. We compare the curves at even
integers and use concavity between those points.

Fix $s\in\Z$. The sequence $j\longmapsto f(j)f(s-j)$ is symmetric about $s/2$ and log-concave. Its support is
an integer interval, possibly empty. Consequently, its largest
values occur at the integers closest to $s/2$.

Let $A\subset\Z$ contain exactly $m\geq1$ integers.
The half-open interval
\[
\frac{s-m}{2}<j\leq\frac{s+m}{2}
\]
selects exactly $m$ integers closest to $s/2$, choosing
the right boundary point when there is a tie. Therefore
\begin{equation}\label{eq:discrete-pointwise-slice}
\sum_{j\in A}f(j)f(s-j)
\leq
\sum_{\substack{j\in\Z\\ -m<2j-s\leq m}}
f(j)f(s-j).
\end{equation}

Summing over $s\in\Z$ and using
\eqref{eq:discrete-slice-identity}, we obtain
\begin{equation}\label{eq:discrete-set-comparison}
\begin{aligned}
\sum_{j\in A}f(j)
&\leq
\sum_{k=-m+1}^{m}
\sum_{j\in\Z}f(j)f(j-k)\\
&=
\sum_{k=-m+1}^{m}g(k).
\end{aligned}
\end{equation}
Here we used Tonelli's theorem and the substitution
$k=2j-s$, which is a bijection of $\Z$ for each
fixed $j$.

Choose $A$ to contain the $m$ largest masses of $f$.
Since $\{-m+1,\ldots,m\}$ contains $2m$ integers,
\begin{equation}\label{eq:discrete-even-partial-sums}
L_b(2m)
=
\sum_{j\in A}f(j)
\leq
\sum_{k=-m+1}^{m}g(k)
\leq
L_g(2m).
\end{equation}
The last inequality follows because $L_g(2m)$ is the sum
of the $2m$ largest masses of $g$. For $m=0$, both
cumulative masses are zero.

It remains to compare the curves between consecutive even
integers. Concavity places the graph of $L_g$ above its chord
on $[2m,2m+2]$. At the midpoint,
\begin{align*}
L_g(2m+1)
&\geq
\frac12L_g(2m)+\frac12L_g(2m+2)\\
&\geq
\frac12L_b(2m)+\frac12L_b(2m+2)\\
&=
L_b(2m+1).
\end{align*}
Thus \(L_g(m)\geq L_b(m)\) for every integer \(m\geq0\),
which proves \(g\succ b\). Linear interpolation gives
\(L_g(t)\geq L_b(t)\) for all \(t\geq0\), as illustrated in
Figure~\ref{fig:discrete-cumulative-comparison}.
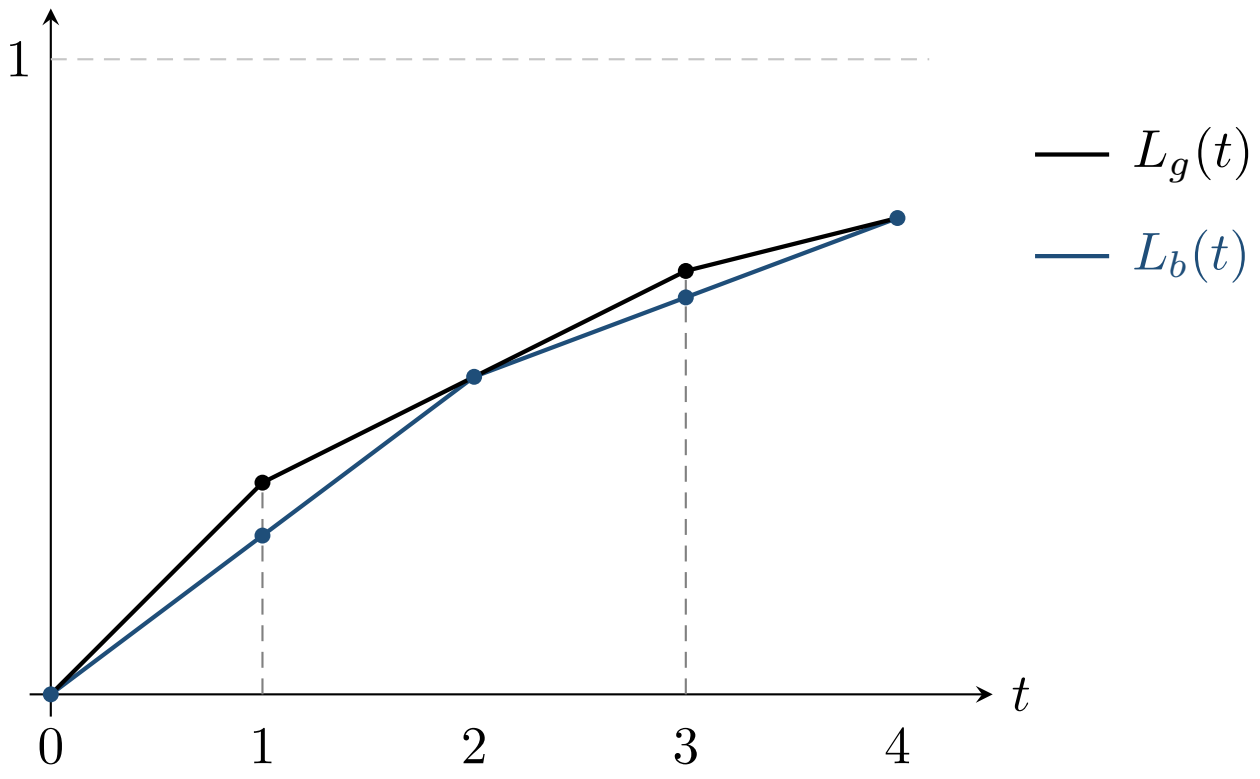
\begin{figure}[H]
\centering
\begin{tikzpicture}[x=1.4cm,y=4.2cm,>=stealth]
  \draw[->] (-.10,0) -- (4.45,0)
    node[right] {$t$};
  \draw[->] (0,-.035) -- (0,1.08);

  \draw[gray!45,densely dashed] (0,1) -- (4.15,1);
  \node[left] at (0,1) {$1$};

  \draw[PaperBlue,thick]
    (0,0) -- (2,.5) -- (4,.75);
  \draw[black,thick]
    (0,0) -- (1,{1/3}) -- (2,.5)
    -- (3,{2/3}) -- (4,.75);

  \foreach \xx/\yy/\bb in
    {1/{1/3}/.25,3/{2/3}/.625} {
    \draw[gray,densely dashed]
      (\xx,0) -- (\xx,\yy);
    \fill[black] (\xx,\yy) circle (1.5pt);
    \fill[PaperBlue] (\xx,\bb) circle (1.5pt);
  }

  \foreach \xx/\yy in {0/0,2/.5,4/.75} {
    \fill[PaperBlue] (\xx,\yy) circle (1.5pt);
  }

  \foreach \xx in {0,...,4} {
    \node[below] at (\xx,-.025) {$\xx$};
  }

  \draw[black,thick] (4.65,.85) -- (5.00,.85);
  \node[right] at (5.02,.85) {$L_g(t)$};

  \draw[PaperBlue,thick] (4.65,.69) -- (5.00,.69);
  \node[right,text=PaperBlue] at (5.02,.69) {$L_b(t)$};
\end{tikzpicture}
\caption{The cumulative mass comparison. The black graph
$L_g$ lies above the blue graph $L_b$, which is affine on
each interval $[2m,2m+2]$. The example shown is the geometric
law $f(j)=2^{-j-1}$, $j\geq0$. Here the curves agree at even
integers, and the blue segments are chords of the black graph.}
\label{fig:discrete-cumulative-comparison}
\end{figure}

We now return to the quantity with which we began,
$\sum_{k\in\Z}g(k)^p$. Since $g\succ b$ and
$t\mapsto t^p$ is convex for $p>1$, Karamata's inequality
for summable sequences gives
\begin{align*}
\sum_{k\in\Z}g(k)^p
&=
\sum_{i\geq1}(g_i^\downarrow)^p\\
&\geq
\sum_{i\geq1}b_i^p\\
&=
2\sum_{i\geq1}
\left(\frac{f_i^\downarrow}{2}\right)^p\\
&=
2^{1-p}\sum_{j\in\Z}f(j)^p.
\end{align*}
This proves \eqref{eq:discrete-RS-power-bound}.
Taking logarithms and dividing by $1-p<0$ yields
\[
H_p(X-X')\leq H_p(X)+\log2,
\qquad 1<p<\infty.
\]

\end{proof}

\section*{Acknowledgements}
The author thanks S. Brazitikos for many helpful discussions and
suggestions. The author also thanks E. Putterman for conversations
during a visit to the Institut Henri Poincar\'e, where this work began.
The author gratefully acknowledges the organizing committee's financial
support for the visit. 

\section*{AI disclosure}

The mathematical ideas developed in this paper are due to the
author. The author used ChatGPT primarily to help them understand
the proof in \cite{HanZhanZhouZhu}. They also used it for editing, checking calculations, to clarify some technical points and proofreading the manuscript. After reviewing and revising the
manuscript, the author take full responsibility for its content.

\begin{singlespace}
\providecommand{\bysame}{\leavevmode\hbox to3em{\hrulefill}\thinspace}
\providecommand{\MR}{\relax\ifhmode\unskip\space\fi MR }
\providecommand{\MRhref}[2]{%
  \href{http://www.ams.org/mathscinet-getitem?mr=#1}{#2}
}
\providecommand{\href}[2]{#2}

\end{singlespace}

\setlength{\parskip}{0pt}
\setstretch{1}
\end{document}